\documentclass{amsart}
\usepackage{amsmath}
\usepackage{color}
\usepackage{mathtools}
\usepackage{amssymb,booktabs}
\usepackage[bookmarksnumbered,hidelinks]{hyperref}
\hypersetup{pdftitle={Ricci Pinching and Complete K\"ahler--Einstein Metrics},pdfauthor={Hanzhang Yin}}

\ifdefined\pdfgentounicode
  \input glyphtounicode
  \begingroup
  \def\delimitermap#1#2{
    \pdfglyphtounicode{#1big}{#2}\pdfglyphtounicode{#1Big}{#2}
    \pdfglyphtounicode{#1bigg}{#2}\pdfglyphtounicode{#1Bigg}{#2}}
  \delimitermap{parenleft}{0028}\delimitermap{parenright}{0029}
  \delimitermap{bracketleft}{005B}\delimitermap{bracketright}{005D}
  \delimitermap{braceleft}{007B}\delimitermap{braceright}{007D}
  \delimitermap{angbracketleft}{27E8}\delimitermap{angbracketright}{27E9}
  \delimitermap{radical}{221A}
  \def\operatormap#1#2{
    \pdfglyphtounicode{#1text}{#2}\pdfglyphtounicode{#1display}{#2}}
  \operatormap{integral}{222B}\operatormap{summation}{2211}
  \operatormap{product}{220F}\operatormap{union}{22C3}
  \operatormap{intersection}{22C2}
  \pdfglyphtounicode{vextendsingle}{007C}
  \pdfglyphtounicode{vextenddouble}{2016}
  \pdfglyphtounicode{square}{25FB}
  \pdfglyphtounicode{dotlessj}{0237}
  \pdfglyphtounicode{parenlefttp}{239B}
  \pdfglyphtounicode{parenleftex}{239C}
  \pdfglyphtounicode{parenleftbt}{239D}
  \pdfglyphtounicode{parenrighttp}{239E}
  \pdfglyphtounicode{parenrightex}{239F}
  \pdfglyphtounicode{parenrightbt}{23A0}
  \endgroup
\fi

\newtheorem{result}{Theorem}

\newtheorem{theorem}{Theorem}[section]
\newtheorem{lemma}[theorem]{Lemma}
\newtheorem{proposition}[theorem]{Proposition}
\newtheorem{corollary}[theorem]{Corollary}

\numberwithin{equation}{section}
\allowdisplaybreaks[1]

\newcommand{\Ric}{\operatorname{Ric}}
\newcommand{\ddc}{dd^c}
\newcommand{\tr}{\operatorname{tr}}
\newcommand{\supp}{\operatorname{supp}}
\newcommand{\avsign}[1]{\vcenter{\hbox{\ooalign{\hfil$#1\int$\hfil\cr
    \hfil\raise.23ex\hbox{\rule{.64em}{.46pt}}\hfil\cr}}}}
\newcommand{\av}{\mathop{\mathchoice{\avsign\displaystyle}{\avsign\textstyle}
    {\avsign\scriptstyle}{\avsign\scriptscriptstyle}}\nolimits}

\newcommand{\step}[1]{\par\medskip\noindent\textit{#1}\quad\ignorespaces}

\newcommand{\setsectionmark}[2]{\markboth{}{\S#1\quad #2}}
\newcommand{\runninghead}[1]{\expandafter\setsectionmark\expandafter{\number\value{section}}{#1}}
\makeatletter
\def\ps@ricci{
  \def\@oddhead{\hbox to\textwidth{\small\scshape K\"ahler--Einstein Metrics\hfil
    \normalfont\small\rightmark\llap{\raisebox{-3pt}[0pt][0pt]{\rule{\textwidth}{.3pt}}}}}
  \let\@evenhead\@oddhead
  \def\@oddfoot{\hfil\thepage\hfil}
  \let\@evenfoot\@oddfoot
  \let\@mkboth\markboth
}
\makeatother

\begin{document}

\title[K\"ahler--Einstein Metrics]{Ricci Pinching and Complete\\
K\"ahler--Einstein Metrics}

\author{Hanzhang Yin}
\address{School of Mathematics, Harbin Institute of Technology,
         Harbin, Heilongjiang 150001, China}
\email{3199877769@qq.com}
\email{YinHZ@hit.edu.cn}

\begin{abstract}
Let \((X^n,g)\) be a connected complete K\"ahler manifold of complex
dimension \(n\ge2\), and let \(R\) be its complex scalar
curvature. Suppose that for some fixed constant \(\kappa>0\),
 $-\Ric(g)\ge\kappa(-R)g\ge0$ and $\Ric(g)\not\equiv0.$
Then \(X\) admits a complete K\"ahler--Einstein metric \(k\) with
\(\Ric(k)=-k\).
\end{abstract}

\setbox\abstractbox=\vtop{
  \unvbox\abstractbox\unskip\kern2pt
  \normalfont\Small\leftskip=3pc\rightskip=3pc
  \noindent\textit{Keywords.} K\"ahler--Einstein metrics, Ricci pinching,
  complex Monge--Amp\`ere equation, pluricanonical sections.\par
}
\maketitle
\pagestyle{ricci}

\section{Introduction}\label{intro}\runninghead{Introduction}

Cheng and Yau \cite[Theorem~8.2, p.~542]{CY} proved that a complete
K\"ahler manifold \((X,g)\) admits a unique complete K\"ahler--Einstein
metric \(k\) with \(\Ric(k)=-k\) if \(\Ric(g)\le-cg\) for some \(c>0\),
the injectivity radius has a positive lower bound, and the curvature
tensor and all its covariant derivatives are bounded.
Wu and Yau \cite[Theorem~3]{WY} obtained the same conclusion when the
holomorphic sectional curvature lies between two negative constants.
It also follows from \cite[Theorem~1.5]{WYcover} that if \(\Ric(g)\le-cg\) for some \(c>0\)
and the real sectional curvature is bounded below, then \(X\) admits a unique
complete K\"ahler--Einstein metric \(k\) with \(\Ric(k)=-k\),
uniformly equivalent to \(g\).

We study pointwise pinching of the Ricci tensor. We identify Hermitian metrics
with their associated forms and set
\(d^c=\tfrac{i}{2}(\bar\partial-\partial)\). Then
\(\ddc=i\partial\bar\partial\) and
\begin{equation}\label{conventions}
 \Ric(g)=-\ddc\log\det(g_{i\bar j}),\qquad R=\tr_g\Ric(g).
\end{equation}
The associated real metric \(g_{\mathbb R}=2\Re(g_{i\bar j}\,dz^i\otimes d\bar z^j)\)
has scalar curvature \(2R\).

\begin{result}\label{main}
Let \((X^n,g)\) be a connected complete K\"ahler manifold of complex
dimension \(n\ge2\). Suppose that for some fixed constant \(\kappa>0\),
\begin{equation}\label{pinch}
 -\Ric(g)\ge\kappa(-R)g\ge0,\qquad \Ric(g)\not\equiv0.
\end{equation}
Then \(X\) admits a complete K\"ahler--Einstein metric \(k\) with
\(\Ric(k)=-k\).
\end{result}

By \eqref{pinch}, the eigenvalues of \(-\Ric(g)\) lie in
\([\kappa|R|,|R|]\) pointwise. 

\begin{corollary}\label{absolute}
Let \((X^n,g)\) be a connected complete noncompact K\"ahler manifold,
\(n\ge2\). Suppose that for some \(K\ge1\),
\begin{equation}\label{abs-pinching}
       |\Ric(g_{\mathbb R})(v,v)|\le K|\Ric(g_{\mathbb R})(w,w)|
\end{equation}
for all unit vectors \(v,w\in T_xX\) at each \(x\in X\). Then \(X\)
admits a complete K\"ahler metric \(k\) with \(\Ric(k)=0\) or \(\Ric(k)=-k\).
\end{corollary}

\begin{proof}
By \eqref{abs-pinching}, a zero in one direction forces the Ricci
tensor to vanish at that point. Continuity on the unit sphere then
shows that \(\Ric(g)\) is either definite
or zero at each point. Put \(\kappa_0=1/(nK)\). Since the eigenvalues
have the same sign, their absolute values lie in
\([\kappa_0|R|,|R|]\).

Let \(P=\Ric(g)\) on \(\{R>0\}\) and \(P=0\) elsewhere. Then \(P\)
is continuous, \(P\ge\kappa_0(\tr_gP)g\), and \(dP=0\) in distributions.
Indeed, choose a smooth function \(\chi\) equal to zero on
\((-\infty,1]\) and to one on \([2,\infty)\). Since \(d\Ric(g)=0\),
\[
 d\big(\chi(R/\epsilon)\Ric(g)\big)
   =\epsilon^{-1}\chi'(R/\epsilon)\,dR\wedge\Ric(g) .
\]
On \(\{\epsilon\le R\le2\epsilon\}\) we have \(|\Ric(g)|_g\le2\epsilon\).
Thus the right-hand side tends to zero in \(L^1_{\rm loc}\) by
dominated convergence, while \(\chi(R/\epsilon)\Ric(g)\to P\) locally
uniformly.

If \(\supp P\) were nonempty and different from \(X\), it would have
a boundary point by connectedness. In a chart about this point choose
a relatively compact ball \(\{t<t_0\}\), \(t=|z-z_0|^2\), centered
outside \(\supp P\) and meeting \(\{P\ne0\}\). The compactly supported
\(C^2\) function \(\varphi(t)=(e^{-at}-e^{-at_0})_+^3\) satisfies
\(\varphi'<0\) and \(\varphi''\ge a|\varphi'|\) in the ball. For any
real \((1,1)\)-form \(H\),
\[
 n(n-1)H\wedge P\wedge g^{n-2}
 =\langle H,(\tr_gP)g-P\rangle_g\,g^n .
\]
The eigenvalues of \((\tr_gP)g-P\) lie between
\((n-1)\kappa_0\tr_gP\) and \(\tr_gP\). On the intersection of
the closed ball with \(\supp P\), \(|\partial t|_g^2\) has a
positive lower bound and \(\tr_g\ddc t\) is bounded. Taking
\(H=\ddc\varphi=\varphi''\,dt\wedge d^ct+\varphi'\ddc t\) and \(a\)
sufficiently large gives \(\ddc\varphi\wedge P\wedge g^{n-2}\ge0\), strictly wherever
\(P\ne0\) in the ball. Its integral is zero by closedness of \(P\)
and \(g\), a contradiction.

If \(P\not\equiv0\), its support is all of \(X\) and
\(\Ric(g)\ge0\) by continuity. Now \eqref{abs-pinching} gives
\(\Ric(g_{\mathbb R})\ge(2nK)^{-1}(2R)g_{\mathbb R}\ge0\).
Since \(X\) is noncompact, the theorem of Deng and Ji
\cite[Theorem~1.1]{DengJi} (see also \cite[Theorem~D(1)]{Yin})
implies that \(g\) is Ricci-flat, a contradiction.

Consequently \(P\equiv0\) and \(\Ric(g)\le0\). If \(\Ric(g)\equiv0\),
the given metric suffices. Otherwise \eqref{pinch} holds with
\(\kappa=\kappa_0\), and Theorem~\ref{main} gives the second alternative.
\end{proof}

To prove Theorem~\ref{main} we seek a smooth function \(u\) satisfying
\begin{equation}\label{Einstein}
 k=-\Ric(g)+\ddc u>0,\qquad k^n=e^u g^n .
\end{equation}
By \eqref{conventions}, \(\Ric(k)=\Ric(g)-\ddc u=-k\).
Local smooth convergence alone does not ensure completeness.

In Section~\ref{strict} we perturb \(g\) to make its Ricci curvature
strictly negative and settle the compact case. For noncompact \(X\),
we prove Proposition~\ref{reverse} in Section~\ref{local}
and use it in Section~\ref{sec:radius} to establish \eqref{balanced}.
In Section~\ref{sections} this bound yields the pluricanonical
sections of Proposition~\ref{sectionprop}. In Section~\ref{auxiliary}
we solve \eqref{MA} on the open sets defined by \eqref{jacobian}.
Using the comparison principle of Section~\ref{comparison}
(Lemma~\ref{growthcompare}), we obtain a global solution of
\eqref{Einstein} in Section~\ref{limit}. The distance bound
\eqref{proper} in Section~\ref{complete} proves completeness.

\medskip
\noindent\textbf{Declaration on the use of AI tools.}
The author used GPT to assist in developing and checking mathematical
arguments and preparing the manuscript. The author takes full
responsibility for its content.

\medskip
\noindent\textbf{Motivation.}
The present work is motivated by my earlier work on K\"ahler--Einstein metrics \cite{YinKE} and my recent resolution of the Hamilton-Ni Ricci pinching conjecture \cite{Yin}. My original question was whether a complete K\"ahler manifold with Ricci curvature bounded between two negative constants admits a complete negative K\"ahler--Einstein metric. I then found that the two-sided Ricci curvature bound could be weakened to a negative Ricci pinching condition.

\clearpage
\markboth{}{Contents}
\tableofcontents

\clearpage
\section{Strict positivity and local curvature estimates}\label{sec:local}\runninghead{Local curvature estimates}

We write \(d=2n\), \(dV=g^n\), \(|E|=\int_E dV\), and
\(\av_E f=|E|^{-1}\int_E f\,dV\). We use the complex Laplacian
\(\Delta_g=\tr_g\ddc\) and the real Laplacian
\(\Delta_{\mathbb R}=2\Delta_g\), both with nonpositive spectrum.
For real functions let
\[
 \Gamma_g(f,h)=\tfrac12\langle\nabla f,\nabla h\rangle_{g_{\mathbb R}},
 \qquad \Gamma_g(f)=\Gamma_g(f,f)=|\partial f|_g^2 .
\]
We omit the subscript on \(\Gamma_g\) when the metric is clear.
Products of differential forms denote wedge products. We sometimes
multiply \(dV\) by a constant to normalize the volume of a ball.
The positive constants \(c,C\) may vary from line to line.
We write \(f\asymp h\) if \(ch\le f\le Ch\).

\subsection{Strict positivity}\label{strict}
We first show that a perturbation of the metric makes the Ricci
curvature strictly negative. More precisely, we construct a smooth
function \(v\) such that
\begin{equation}\label{perturb}
 \tfrac12 g\le g'=g+\ddc v\le2g,\qquad
 -\Ric(g')\ge\kappa'(-R(g'))g'>0 ,
\end{equation}
where \(\kappa'>0\) depends only on \(n\) and \(\kappa\).
The construction uses a bound on the order of vanishing of \(R\).

\step{Order of vanishing.}
Fix \(x\in X\). In holomorphic coordinates, let \(G\) be the constant
metric \(g(x)\) and set
\[
 Q=|z-x|_G^2,\qquad T=-\tr_G\Ric(g),\qquad I(s)=\int_{Q<s}T\,dV_G .
\]
For small \(s\) we have \(G/2\le g\le2G\) on \(\{Q<s\}\).
In the radial complex direction \(\xi\) of unit \(G\)-length,
\eqref{pinch} gives \(T+\Ric(g)(\xi,\bar\xi)\ge\epsilon T\), where
\(\epsilon=\kappa/(4n)\). Since the Ricci form is closed,
\(\partial_i\Ric(g)_{j\bar k}=\partial_j\Ric(g)_{i\bar k}\).
Thus \(T\,\mathrm{Id}+G^{-1}\Ric(g)\) is divergence free.
Pairing it with the radial vector field \(z-x\) and applying the
coarea formula gives
\[
 (n-1)I(s)=s\int_{Q=s}\big(T+\Ric(g)(\xi,\bar\xi)\big)
       \frac{d\sigma_G}{|\nabla Q|_G}\ge\epsilon s I'(s).
\]
Here \(d\sigma_G\) is the surface measure corresponding to \(dV_G=G^n\).
Integration gives \(I(s)\ge I(s_0)(s/s_0)^{(n-1)/\epsilon}\)
for \(0<s<s_0\). Choose an integer \(N>(n-1)/\epsilon\).
If all even derivatives of \(R\) at \(x\), including its value, vanish
through order \(2N\), Taylor expansion at opposite vectors and the sign
of \(R\) give \(|R|=O(Q^{N+1})\). Thus \(I(s)=O(s^{N+1+n})\),
which forces \(I(s_0)=0\). At each point of \(\overline{\{R<0\}}\)
at least one of these derivatives is therefore nonzero. This remains
true in a neighborhood of the point, so \(\overline{\{R<0\}}\) is open.
It is nonempty by \eqref{pinch} and hence equals \(X\).

\step{The perturbation.}
For \(1\le m\le N\) take
\begin{equation}\label{tau}
 \ell_0=0,\quad \ell_m-\ell_{m-1}=16(N+1-m),\qquad
 F_m=-\tau^{\ell_m}\Delta_g^{m-1}R,\qquad v=\sum_{m=1}^N F_m^2.
\end{equation}
We shall choose a smooth positive function \(\tau\) small in \(C^4\)
on each relatively compact coordinate chart. We need estimates that
are uniform as the order of vanishing of \(R\) varies. On a compact
subset of a chart, use uniformly bounded linear changes of coordinates
to arrange that \(g(x)=I\). Put \(t=\tau(x)<1\) and \(\ell_{N+1}=\ell_N\).
Let \(\ell\) be the piecewise linear interpolant of the \(\ell_m\) and
write \(w_j=\ell(j/2)\). In real coordinates set
\[
 M=\max\Big\{\sqrt{-R(x)},\ \max_{1\le m\le N}
 t^{\ell_m}|\partial_{\mathbb R}^{2m}R(x)|\Big\}\ge c_{\rm loc}t^{\ell_N}.
\]
Here \(\partial_{\mathbb R}^j\) denotes the array of all real
partial derivatives of order \(j\). The lower bound follows by compactness
from the order of vanishing estimate. For \(0\le j\le2N+2\),
\begin{equation}\label{derivRic}
 |\partial_{\mathbb R}^j R|+|\partial_{\mathbb R}^j\Ric(g)|
       \le C_{\rm loc} M t^{-w_j}.
\end{equation}
To see this, take a supporting slope \(b\) of the concave function
\(w(j)=\ell(j/2)\) at \(j\), and set \(r=c_{\rm loc}t^b\).
In the Taylor expansion of \(R(x+z)+R(x-z)\) on this ball every term,
including the remainder of order \(2N+2\), is \(O(Mt^{-w_j+bj})\).
Both summands are nonpositive, so the same bound holds for \(|R|\)
and, by \eqref{pinch}, for \(|\Ric(g)|\). On rescaling to the unit ball
we have the same bound for the derivatives of order \(2N+2\).
The supremum of the Taylor polynomial controls its coefficients by
equivalence of norms. Rescaling back proves \eqref{derivRic}.

Set \(q_m=8(N-m)+4\). The identity
\[
 \ell_m-w_j+q_m(j-2m)=2(j-2m)^2+2(j\bmod 2)
\]
separates the terms of order \(2m\) in \eqref{derivRic}.
Along any sequence in the chart with \(t\to0\), pass to a subsequence
on which all the normalized even derivatives converge. Uniformly for
\(z\) in bounded sets,
\[
  \frac{-t^{\ell_m}\Ric(g)_{x+t^{q_m}z}}{Mt^{2mq_m}}\longrightarrow P_m(z).
\]
Here \(P_m\) is a closed semipositive form with homogeneous polynomial
coefficients of degree \(2m\), possibly zero. It satisfies
\(P_m\ge\kappa(\tr_e P_m)e\) for the constant metric \(e\) with matrix \(I\).
The same identity applied to \eqref{tau} shows that the derivatives of
\(F_m\) of order \(j\le4\) are \(O(Mt^{(2-j)q_m})\), with an extra factor
\(t^3\) unless \(j=2\). Each derivative falling on \(\tau^{\ell_m}\) brings
a factor at most \(Ct^{-1}\) in place of \(t^{-q_m}\).
More precisely, the part with \(a\)
derivatives on \(\tau^{\ell_m}\) involves a derivative of \(R\) of order \(i\le
2m-2+j-a\). Its exponent beyond \((2-j)q_m\) is at least
\[
 2(i-2m)^2+2(i\bmod 2)+(2m-2+j-i)q_m-a .
\]
It is zero only for \(j=2,\ i=2m,\ a=0\). In this case the normalized
Hessian tends to that of the quadratic polynomial
\(Q_m=\Delta_e^{m-1}\tr_e P_m\). Thus all derivatives of \(v\) of order
less than four are \(o(M^2)\), and
\begin{equation}\label{riclimit}
 \frac{\ddc\log\det(I+g^{-1}\ddc v)}{M^2}\longrightarrow
 \sum_{m=1}^N \ddc\Delta_e(Q_m^2)(0).
\end{equation}
Indeed, the fourth derivatives are
\(O(M^2)\), and the nonlinear error is bounded by a constant times
\(|g^{-1}\ddc v|\,|\partial_{\mathbb R}^2(g^{-1}\ddc v)|+|\partial_{\mathbb
R}(g^{-1}\ddc v)|^2\).

Since \(P_m\) is closed, \(\ddc Q_m=\Delta_e^m P_m\), where
\(\Delta_e\) acts on the coefficients. By homogeneity this is a
positive multiple of the spherical mean of \(P_m\), hence positive
definite if \(P_m\ne0\). In that case
\[
 \ddc\Delta_e (Q_m^2)(0)=2(\Delta_e Q_m)\ddc Q_m+2\ddc |\partial Q_m|_e^2
\]
is positive definite as well, since the second term is semipositive.
The integral of \(\tr_e P_m\) over the unit sphere controls the
coefficient norm of \(P_m\) by positivity and equivalence of norms.
Thus the last matrix is bounded above by a constant times the square
of this integral times \(e\). The first summand gives the corresponding
lower bound by pinching of the spherical mean.

The limit of \(-\Ric(g)_x/M^2\) satisfies the original pinching
inequality. If it vanishes, some \(P_m\ne0\) by the definition of \(M\),
since the leading derivatives of the trace are those of \(-R\).
As \(-\Ric(g')=-\Ric(g)+\ddc\log\det(I+g^{-1}\ddc v)\),
\eqref{riclimit} gives \eqref{perturb} by contradiction on each compact
subset of a chart. The pinching constant can be chosen in terms of
\(n,\kappa\) alone. To choose \(\tau\) globally,
take a locally finite smooth partition of unity with compact
supports and multiply its \(j\)-th member by a positive constant small
enough that its \(C^4\) norm on every overlapping chart is at most
\(2^{-j}\) times the required local tolerance. Sum the resulting functions
to obtain \(\tau\).

The compact case now follows from the Aubin--Yau theorem \cite[p.~129]{AY}, since
the Ricci form of \(g'\) represents \(2\pi c_1(X)\) and is negative. We henceforth
assume that \(X\) is noncompact and use \(g\) for the complete metric
\(g'\) in \eqref{perturb}. We keep the notation \(\kappa\) for its
pinching constant. In particular \(|R|=-R>0\) from now on.

\subsection{Local integral estimates}\label{local}
We shall compare the \(L^p\) average of \(|R|\) with its mean on the
same ball. The constants must be independent of the volume of the ball.
Write \(B_s=B_g(x,s)\) when the center is clear, and let \(aD\)
denote the ball concentric with \(D\) whose radius is \(a\) times
that of \(D\). For \(p\ge1\) put
\begin{equation}\label{Kp}
 K_p(x,r)=r^2\left(\av_{B_g(x,r)}|R|^p\right)^{1/p}.
\end{equation}

\begin{proposition}\label{reverse}
There exist \(p>n\), \(\eta>0\) and \(C>0\), depending only on
\(n,\kappa\), with the following property. If \(D_0=B_g(x,r)\) and
\(K_p(y,s)\le\eta\) for all \(y\in1000D_0\) and \(0<s\le1000r\), then
\begin{equation}\label{same}
 (\av_{D_0}|R|^p)^{1/p}\le C\av_{D_0}|R|,\qquad
 \int_{2D_0}|R|\le C\int_{D_0}|R|.
\end{equation}

\end{proposition}
We first prove a reverse H\"older inequality with the mean on
\(2D_0\) and then compare the integrals on \(D_0\) and \(2D_0\).
We begin with the local estimates used in both arguments.

\subsubsection{Volume comparison and local Sobolev inequalities}\label{localineq}
Fix \(p>n\) for the moment. Under the smallness assumption of
Proposition~\ref{reverse}, the bound
\(\Ric(g_{\mathbb R})\ge-|R|g_{\mathbb R}\) and
\cite[Theorem~2.1]{DWZ} give
\begin{equation}\label{volcmp}
 \frac{|B_s|}{|B_t|}\ge \frac12\left(\frac{s}{t}\right)^d
 \qquad(0<s<t)
\end{equation}
on concentric balls in the indicated range. In particular, volume is
doubling there. For the Poincar\'e and Sobolev inequalities we apply
\cite[Corollary~4.1]{YZ} on balls whose tenfold dilates lie in this
range. The normalized Neumann isoperimetric inequality then holds with
a dimensional constant once \(\eta\) is sufficiently small in terms
of \(d,p\). Rescale the ball under consideration to \(B_2\) and
normalize its volume to one. Applying the coarea formula to the
parts above and below a median gives
\[
 \|w-\av_{B_2}w\|_{d/(d-1)}\le C_d\|\nabla w\|_1 .
\]
Set \(q=2d/(d-2)=2n/(n-1)\) and \(a=2(d-1)/(d-2)\).
Apply this inequality to \(|w|^a\). H\"older's inequality bounds both the
mean term and the derivative term by \(C_d\|w\|_q^{a-1}(\|w\|_2+\|\nabla
w\|_2)\), giving the Sobolev inequality. Applying the \(L^1\)
Poincar\'e inequality to the squares of the positive and negative
deviations from a median and using Cauchy--Schwarz gives the \(L^2\)
Poincar\'e inequality.

Write \(\|\cdot\|_{a,E}\) for the \(L^a\) norm on \(E\) with respect
to this fixed measure. On \(K=\overline B_{7/4}\) we have
\begin{equation}\label{sob}
 \|w\|_{q,K}\le C(\|w\|_2+\|\nabla w\|_2),\qquad
 \|\nabla w\|_{q,K}\le C(\|\Delta_g w\|_2+\|\nabla w\|_2).
\end{equation}
Indeed, integrate the Bochner formula with the square of a fixed cutoff \(\xi\) in
\(B_2\), equal to one on \(K\). Integration by parts in \(\langle\nabla
w,\nabla\Delta_{\mathbb R} w\rangle\) and Cauchy's inequality give
\[
 \int \xi^2|\nabla^2 w|^2\le C\int((\Delta_{\mathbb R} w)^2+|\nabla w|^2)+C\int |R|\xi^2|\nabla w|^2.
\]
The last integral is at most \(\|R\|_{n,B_2}\|\xi\nabla w\|_q^2\) and is
absorbed by applying the Sobolev inequality and Kato's inequality to
\(\xi|\nabla w|\). The constants in \eqref{sob} are independent of
\(p\), which allows us to choose \(p\) later.

\begin{lemma}\label{iteration}
Let \(B_{2s}=B_g(x,2s)\) satisfy \eqref{volcmp} and the
local Poincar\'e and Sobolev inequalities of Section~\ref{localineq}.
Let \(P\ge0\)
with \(s^2(\av_{B_{2s}}P^p)^{1/p}\le C_0\) for \(p>d/2\). For locally
bounded \(w\ge0\) in \(W^{1,2}_{\rm loc}\) the following estimates hold for
weak inequalities, with constants allowed to depend on \(p,C_0\).
\begin{align*}
 \Delta_g w\ge-Pw&\ \Longrightarrow\ \sup_{B_s} w\le C_a(\av_{B_{2s}}w^a)^{1/a} \quad(a>0),\\
 \Delta_g w\le Pw&\ \Longrightarrow\ (\av_{B_{3s/2}}w^{a_0})^{1/a_0}\le C\inf_{B_s}w \quad\text{for some }a_0>0.
\end{align*}
For a locally bounded nonnegative subsolution with absorption,
\begin{equation}\label{absorb}
 \Delta_g w\ge n w^{1+1/n}-Pw\quad\Longrightarrow\quad
                  s^{2n}\sup_{B_s} w\le C.
\end{equation}
The supremum and infimum are understood in the essential sense.
Upper bounds hold pointwise for the upper semicontinuous
representative obtained by local subharmonic regularization.
\end{lemma}
\begin{proof}
Rescale to \(s=1\). H\"older's inequality and interpolation give
\(\int
P\zeta^2\le\varepsilon\|\zeta\|_q^2+C\varepsilon^{-d/(2p-d)}\|\zeta\|_2^2\).
After adding a small positive constant to \(w\), test by \(\chi^2w^{a-1}\)
with \(a\ge2\) in the first inequality and \(a<0\) in the second. In either
case the Sobolev inequality and absorption give
\[
 \|w^{a/2}\|_{q,B_r}^2\le
 \frac{C(1+|a|)^C}{(\ell-r)^2}\|w^{a/2}\|_{2,B_\ell}^2
 \qquad(1\le r<\ell\le2),
\]
with the fixed probability measure on \(B_2\). Iterate, multiplying
\(|a|\) by \(q/2\)
at each step and halving the gaps between the radii. The logarithm of
the product of the constants is bounded by \(C_a\sum_{j\ge0}(j+1)(2/q)^j\).
For \(0<a<2\),
interpolate the initial \(L^2\) norm against the supremum on a larger ball
and absorb on concentric balls with dyadic gaps. For the lower bound test
with \(\chi^2/w\). On each interior ball \(B_t\) this gives
\(\av_{B_t}|\nabla\log w|^2\le Ct^{-2}\), where we use
\eqref{volcmp} to bound the potential. The Poincar\'e inequality
and the local John--Nirenberg inequality on
doubling balls give
\((\av w^{a_0})(\av w^{-a_0})\le C\)
on \(B_{3/2}\) for some small \(a_0>0\). One may cover this ball by a
bounded number of smaller balls with doubles in \(B_2\), comparing the means
of \(\log w\) on overlapping balls by the Poincar\'e inequality. This relates the negative
powers to the stated positive moment. Let the added constant tend to zero.
The estimates hold for any fixed
interior radii.

For the last assertion rescale the unknown to \(v=s^{2n}w\). Test with
\(\eta^{2a}v\) for \(a=2n+1\), where \(\eta\) is one on \(B_{3/2}\) with
bounded gradient and compact support in \(B_2\). Absorb the potential term
by the same interpolation applied to \(\eta^a v\). Then
\[
 \int\eta^{2a}v^{2+1/n}\le C\int\eta^{2a-2}v^2 .
\]
Since \(\eta^{2a}v^{2+1/n}=(\eta^{2a-2}v^2)^{1+1/(2n)}\),
Jensen's inequality gives a uniform \(L^2\) bound on \(B_{3/2}\).
The first estimate now gives \eqref{absorb}.
\end{proof}

\subsubsection{A quadratic inequality and a reverse H\"older estimate}\label{weakpart}
To prove Proposition~\ref{reverse}, let \(A=-t\Ric(g)\) for some constant \(t>0\), and set \(s=\tr_g A\),
\(W=1+s\). For \(0\le j\le n-2\) define a symmetric bilinear form on
real \((1,1)\)-forms by
\[
 M(P,Q)g^n=P\wedge Q\wedge(g+A)^j\wedge g^{n-2-j},
 \quad h=M(g,g),\quad \mathcal P v=-M(g,\ddc v)/h .
\]
Then \(h\asymp W^j\), \(M(A,A)\ge cW^js^2\) and \(M(g,dv\wedge d^c v)\asymp
h\Gamma(v)\) by pinching. The mixed discriminant inequality \cite[Theorem~3.1]{Li} gives
\(h M(E,E)\le M(g,E)^2\). For \(\chi,v\in C_c^\infty(X,\mathbb R)\) apply it to \(E=\chi A+\ddc v\). Since the forms are closed, integration by parts eliminates
\(\int M(\ddc v,\ddc v)\) and moves one derivative in the cross term onto \(\chi\).
Thus with \(\nu=h\,d\mu\) and \(F=\chi M(g,A)/h\),
\begin{equation}\label{quad}
 c\int W^js^2\chi^2\,d\mu
 \le\|F-\mathcal P v\|_{2,\nu}^2+C\int W^js|\nabla\chi|\,|\nabla v|\,d\mu .
\end{equation}
Here \(\mu\) is any constant multiple of \(dV\).
We take \(v=(1+\mathcal P)^{-1}F\) in \eqref{quad}.
The operator \(\mathcal P\) is in divergence form with respect to
\(\nu\), with smooth coefficients and principal symbol uniformly
comparable to \(g^{-1}\). By completeness,
\(C_c^\infty(X)\) is an operator core \cite[Corollary~2.10]{BMS}.
Indeed, a function orthogonal to the range of \(1+\mathcal P\) is
smooth. Testing its equation with the function times the square of a
cutoff on an expanding ball shows that it vanishes. Convergence in
the graph norm implies convergence in energy, so \eqref{quad} holds
for this \(v\). The Markov property and the energy identity give
\begin{equation}\label{resenergy}
 \|v\|_{1,\nu}\le\|F\|_{1,\nu},\qquad
 \|v\|_{2,\nu}^2+c\|\nabla v\|_{2,\nu}^2\le(F,v)_\nu .
\end{equation}

\step{Compactness with a varying weight.}
On any sequence of normalized balls as in Section~\ref{localineq}, with \(\mu(B_2)=1\), assume \(\int_K
s^n\,d\mu\le1\). Write \(M_j(w)=\int W^jw^2\,d\mu\), \(E_j(w)=\int
W^j|\nabla w|^2\,d\mu\). For smooth \(\chi\) supported in any fixed smaller
ball we claim
\begin{equation}\label{compact}
 M_j(\chi)+E_j(\chi)=O(1),\quad M_0(\chi)\to0
       \quad\Longrightarrow\quad M_j(\chi)\to0\qquad(0\le j\le n).
\end{equation}
The case \(j=0\) is immediate. For \(j=1\) use \eqref{quad} at degree zero,
where \(\mathcal P=-\Delta_g/n\) and \(F=s\chi/n\). Set
\(D_*=\max(1,\|s\chi\|_2)\). Then \(v/D_*\) has bounded \(L^2\) norm,
gradient and Laplacian, and its \(L^1\) norm goes to zero since
\(\|s\chi\|_1\le\|s\|_{2,K}\|\chi\|_2\). By \eqref{sob} and interpolation it
tends to zero in \(L^2(K)\), hence globally by \eqref{resenergy} since \(F\) is supported in \(K\). The
cross term is at most
\(C E_1(\chi)^{1/2}\|s\|_{n,K}^{1/2}\|\nabla v\|_{q,K}=O(D_*)\).
Thus \(D_*^2\le1+o(D_*^2)+O(D_*)\). This bounds \(M_2(\chi)\), and Cauchy--Schwarz
gives \(M_1(\chi)\to0\).

For the induction step from \(j\) to \(j+2\), assume the hypotheses at degree \(j+2\). Then
\(\|F\|_{2,\nu}=O(1)\), while
\(\|F\|_{1,\nu}\le C M_{j+2}(\chi)^{1/2}(\int_{\supp\chi}W^j)^{1/2}\).
To show that \(\|F\|_{1,\nu}\to0\), split the integral at \(W=H\).
For fixed \(H\) the integral on \(\{W\le H\}\) tends to zero since
\(M_0(\chi)\to0\). The integral on \(\{W>H\}\) is \(O(H^{-1})\)
uniformly since \(j\le
n-2\). Interpolation of \(L^1\) with the local \(L^q\) bound in \eqref{sob}
now gives \(v\to0\) in \(L^2(K)\). Apply the induction hypothesis to \(v\)
times a cutoff equal to one on the support of \(\chi\). This gives
\((F,v)_\nu\to0\), so by \eqref{resenergy} both terms on the right of \eqref{quad} tend to zero,
the second by \(E_{j+2}(\chi)^{1/2}E_j(v)^{1/2}\). This proves
\eqref{compact}.

\step{The weak reverse H\"older inequality.}
If \(\int_K s\to0\), take a fixed-width cutoff equal to one on \(B_1\) and
supported in \(B_{3/2}\) in \eqref{quad} with \(j=n-2\). Again \(F\) is
bounded in \(L^2(\nu)\) and tends to zero in \(L^1(\nu)\) by
interpolation between the first and \(n\)-th moments. Applying
\eqref{compact} to a cutoff times \(v\), as in the induction step,
and then \eqref{quad} gives \(\int_{B_1}s^n\to0\).
For a ball \(D\) rescaled to \(B_1\), normalize \(A\) so that
\(\int_{2D}s^n\,d\mu=1\). The implication just proved gives, for
every \(\delta>0\), after restoring the original scale,
\begin{equation}\label{outer}
 \int_D |R|^n\le\delta\int_{2D}|R|^n+C_\delta |2D|^{1-n}\Big(\int_{2D}|R|\Big)^n .
\end{equation}
To absorb the first term, cover \(B_i=B_g(x,(2-2^{-i})r)\),
\(i=0,1,\ldots\),
by balls of radii \(2^{-i-6}r\) with bounded overlap after doubling. Each
has volume at least \(c2^{-di}|2D_0|\). The successive integrals \(I_i\) of
\(|R|^n\) therefore satisfy, by \eqref{outer}, \(I_i\le C\delta I_{i+1}+C_\delta C_1^i
|2D_0|(\av_{2D_0}|R|)^n\). Take \(C\delta C_1<1/2\) and iterate. This proves
\((\av_{D_0}|R|^n)^{1/n}\le C\av_{2D_0}|R|\).

To increase the exponent, apply the same absorption to
level sets. Put \(m=\av_{2D_0}|R|\). At level \(t>C_2^{i+1}m\), take at every
point with \(|R|>t\) in the \(i\)-th ball the first dyadic subball with
average \(>t/2\), starting at radius \(2^{-i-3}r\). Volume comparison
\eqref{volcmp} ensures that the averages at the first four scales are at most \(t/2\). Thus the eightfold ball has average
\(\le t/2\). Select disjoint balls whose fourfold dilates cover the set.
Applying the reverse H\"older inequality with exponent \(n\) on the dilates and using \(\int_{D\cap\{|R|>t/4\}}
|R|\ge t|D|/4\) gives
\[
 \int_{B_i\cap\{|R|>t\}}|R|^n\le Ct^{n-1}\int_{B_{i+1}\cap\{|R|>t/4\}} |R| .
\]
Multiply by \(\epsilon t^{\epsilon-1}\) and integrate in \(t\).
For \(t\le C_2^{i+1}m\) use the estimate with exponent \(n\) on the
covering used in \eqref{outer}. Hence for
\(I_i=\int_{B_i}|R|^{n+\epsilon}\) we get \(I_i\le
C_3^{i+1}|2D_0|m^{n+\epsilon}+C\epsilon I_{i+1}\), with constants uniform
for \(0<\epsilon\le1\). Choose \(\epsilon\) so that
\(C C_3\epsilon<1/2\) and iterate. This fixes \(p=n+\epsilon\)
and gives
\begin{equation}\label{weak}
 \left(\av_{D_0}|R|^p\right)^{1/p}\le C\av_{2D_0}|R|.
\end{equation}
We now choose \(\eta\) for this \(p\).

\subsubsection{Comparison of the averages on concentric balls}\label{sameball}
We next use the closedness of \(\Ric(g)\) to prove doubling for
\(|R|\,dV\). For real \((1,1)\)-forms \(P,T\) set
\begin{equation}\label{pairing}
 Q(P,T)=(\tr_g P)(\tr_g T)-\langle P,T\rangle_g .
\end{equation}
For \(t\ge0\), let \(H=-t\Ric(g)\) and \(V=\tr_g H=t|R|\).
For \(v\in C_c^\infty(X,\mathbb R)\),
\begin{equation}\label{separate}
 \int |(-\Delta_g+V)v|^2
 =\int\big\{|\ddc v-vH|^2+v^2 Q(H,H)+2Q(H,dv\wedge d^c v)\big\}.
\end{equation}
Indeed, \(\int Q(\ddc v,\ddc v)=0\) and \(\int vQ(H,\ddc v)=-\int Q(H,dv\wedge d^c v)\). The last
two terms bound \(V^2v^2+V\Gamma(v)\) from below up to a fixed
positive factor. The argument for the operator core following
\eqref{quad} also applies with a nonnegative potential
\cite[Corollary~2.9]{BMS}. Hence
\begin{equation}\label{graph}
 \|\Delta_g v\|_2+\|Vv\|_2+\|\sqrt V\nabla v\|_2
     \le C\|(-\Delta_g+V)v\|_2 ,
\end{equation}
uniformly in \(t\).

Rescale \(D=B_g(y,\rho)\) to radius one and normalize \(|8D|=1\).
Choose a cutoff \(0\le f\le1\) supported in \(D\), equal to one on
\(\frac12D\), with bounded gradient. Put
\[
 u_t=(1-\Delta_g+t|R|)^{-1}f,\qquad J(t)=\int fu_t.
\]
Here \(R\) denotes the scalar curvature in the rescaled metric. The maximum principle gives
\(0<u_t\le1\). Completing the energy square gives
\begin{equation}\label{variational}
 J(t)=\sup_w\left(2\int fw-\int\{\Gamma(w)+(1+t|R|)w^2\}\right).
\end{equation}
The supremum over the form domain is attained at \(u_t\). Taking a small
fixed multiple of \(f\) gives \(J(0)\ge c\). The bound \(J(t)\le\int
f^2/(1+t|R|)\) gives \(J(t)\to0\). Continuity for \(t>0\) follows by
convexity, and at zero by compactly supported tests. Choose
\(t_D>0\) so that \(J(t_D)=\delta\) with a fixed small \(\delta>0\). Testing the equation with
\(f\) gives
\[
 \int t_D |R| u_{t_D} f\ge\int f^2-C\sqrt\delta\ge c .
\]
By \eqref{graph}, \(\|t_D |R| u_{t_D}\|_2\le C\). Cauchy--Schwarz
therefore gives constants \(c',c''>0\) such that
\begin{equation}\label{fraction}
 |\{t_D |R|\ge c'\}\cap D|\ge c''|D|.
\end{equation}

We claim that \(a/t_D\to0\) implies \(a|R|\to0\) in measure on \(4D\) along
any such sequence. Using \eqref{variational} for \(J(t/2)\) with
\(u_t\) gives
\[
                  \tfrac12\int t|R| u_t^2\le J(t/2)-J(t).
\]
Sum over \(t=t_D,\,t_D/2,\ldots\) down to \(a>0\). The sum telescopes to at
most \(J(0)\), while the number of scales tends to infinity. Some
\(b\in[a,t_D]\) therefore satisfies \(\int b|R| u_b^2\to0\). Write \(u=u_b\).
Let \(\xi\) be a cutoff supported in \(7D\) and equal to one on \(6D\).
By \eqref{graph}, the local Bochner estimate used in \eqref{sob}, and integration of
\(\operatorname{div}(\xi^2|\nabla u|^2\nabla u/(u+h))\),
\begin{equation}\label{quotient}
 \int_{6D}\frac{|\nabla u|^4}{u^2}\le C.
\end{equation}
Indeed, for \(h>0\), differentiation of the denominator gives
\(\int\xi^2|\nabla u|^4/(u+h)^2\). Each remaining term is bounded by
the square root of this integral times
\(C(\|\nabla^2u\|_{2,7D}+\|\Delta_{\mathbb R}u\|_2+\|\nabla u\|_2)\).
Let \(h\downarrow0\). By Cauchy--Schwarz,
\(\int_{6D}|\nabla u|^2/u\le C\).

For fixed small \(\epsilon>0\) choose a nondecreasing cutoff \(\beta\) zero
below \(h_\epsilon>0\), one above \(\epsilon^2\), with \(s\beta'(s)\le
C\epsilon\), by interpolation in \(\log s\). Test \(\Delta_g u\le(1+b|R|)u\) with
\(\xi^2\beta(u)/(u+\epsilon)\), \(\xi=1\) on \(4D\), supported in \(6D\).
The term involving \(\beta'\) and the part of the logarithmic
energy on \(u\le\epsilon^2\) are bounded by \(C\int_{6D}|\nabla u|^2/u\). Indeed, on
\(u\le\epsilon^2\) we have \(u/(u+\epsilon)^2\le1\), and
\(\beta'(u)/(u+\epsilon)\le C/u\) on its transition region. Absorption of
the cutoff derivative gives
\[
 \int_{4D}|\nabla\log(u+\epsilon)|^2\le C+\frac C{\epsilon h_\epsilon}\int b|R| u^2.
\]
Since \(\int fu\ge\delta\), \(u\ge\delta/2\) on a set of volume
bounded below. The Poincar\'e inequality applied to \(\log(u+\epsilon)\)
gives \(\limsup|\{u<\epsilon\}\cap4D|\le C/|\log\epsilon|\).
On the complement, \(a|R|\le b|R|u^2/\epsilon^2\).
First passing to the limit along the sequence and then letting
\(\epsilon\downarrow0\) proves the claim.

Returning to original units, neighboring balls of comparable radii (ratio at
most two, centers within the larger radius) have comparable \(t_D\).
Otherwise \eqref{fraction} for one ball contradicts convergence in
measure for the other. Each ball lies in the fourfold enlargement of the
other, and their volumes are comparable. Taking \(a=t_D/C\) with
\(C\to\infty\) in the claim also gives, for each \(\epsilon>0\), a uniform
bound \(t_D\rho^2|R|\le C_\epsilon\) outside a subset of \(D\)
of relative volume at most \(\epsilon\). Applying H\"older's inequality
and \eqref{weak} on this exceptional set yields
\[
 \int_D |R|\le C_\epsilon |D|/(t_D\rho^2)+C\sqrt\epsilon\int_{2D} |R| .
\]
Apply the covering argument following \eqref{outer} to this inequality. A ball
at level \(i\) can be joined to \(D_0\) by \(C+i\) neighboring balls, by first
enlarging dyadically and then moving the center. Hence the first terms sum
at level \(i\) to at most \(C_\epsilon C_4^{i+1}|D_0|/(t_{D_0}r^2)\).
Choosing \(C\sqrt\epsilon C_4<1/2\) gives \(r^2\av_{D_0}|R|\asymp
t_{D_0}^{-1}\). Comparing \(t_{D_0}\) with \(t_{2D_0}\) now gives
doubling for \(|R|\,dV\). Together with \eqref{weak}, this proves
\eqref{same}. \hfill\qedsymbol

\subsubsection{Reduction to a minimizing segment}
Fix \(p,\eta\) as in Proposition~\ref{reverse}. Set \(b=10^{-6}\)
and define the radius \(r_g(x)\), the ball \(Q_x\) and the rescaled
mean \(A(x)\) by
\begin{equation}\label{radius}
 r_g(x)=\inf_{K_p(y,s)\ge\eta}(d_g(x,y)+s),\quad
 Q_x=B(x,br_g(x)),\quad A(x)=(br_g(x))^2\av_{Q_x} |R| .
\end{equation}
The defining set is nonempty. Otherwise \eqref{volcmp} would give \(|B(o,s)|\le
Cs^d\) for \(s\ge1\), contradicting
\(s^{2p}\int_{B(o,1)}|R|^p\le\eta^p|B(o,s)|\). Completeness, continuity of
ball integrals (spheres have zero volume), and small-scale boundedness on
compact sets give a positive attained minimum. Both \(K_p\) and \(A\) are
continuous in their arguments. The infimum of the distance functions
defining \(r_g\) is 1-Lipschitz. By \eqref{same} and \eqref{volcmp},
\begin{equation}\label{near}
  \begin{gathered}
 A(y)\asymp A(x)\quad(y\in Q_x),\\
 K_p(x,s)\le C A(x)(s/(br_g(x)))^{2-d/p}\quad(0<s\le br_g(x)).
 \end{gathered}
\end{equation}
If \(r_g\ge r_g(x)/2\) on \(B(x,2r_g(x))\), then \(A(x)\ge c_0>0\). Indeed, a
minimizing pair has \(s\ge r_g(x)/2\). Iterating \eqref{near} along minimizing
segments gives \(A(w)\le C A(x)\) throughout \(B(y,s)\). With
\(t=br_g(x)/10\), choose disjoint balls of radius \(t/4\) centered in
\(\overline B(y,s-t/4)\) maximal there. The concentric balls of radius
\(2t\) cover \(B(y,s)\), by moving radially inward. By \eqref{near} and
doubling, summing the \(|R|^p\) integrals gives \(\eta\le K_p(y,s)\le C
A(x)\).

Consequently \(E_\delta=\{A\ge\delta\}\), \(0<\delta<c_0\), lies within
\(4r_g(x)\) of every \(x\). Otherwise one can repeatedly move by at most twice
the current radius and halve it, contradicting positivity at the limit of
this Cauchy sequence.

Suppose now that \(A(p_i)\to0\), and choose \(z_i\) nearest to \(p_i\)
in \(E_\delta\). Rescale \(g\) so that \(d_g(z_i,p_i)=1\).
The quantities \(K_p\) and \(A\) are invariant under this rescaling
when the radii are scaled accordingly. Let \(\gamma:[0,1]\to X\)
be a unit speed minimizing geodesic from \(z_i\) to \(p_i\).
Then
\begin{equation}\label{ray}
 A(z_i)=\delta,\quad A(\gamma(s))\le\delta,\quad
 r_g(\gamma(s))\ge\max(s/4,r_i-s),\qquad r_i=r_g(z_i)\to0 .
\end{equation}
Indeed, \(d_g(\gamma(s),E_\delta)=s\), and \(r_g\) is 1-Lipschitz.
A positive lower bound for \(r_i\) would give a chain of bounded
length in \eqref{near}, contradicting \(A(p_i)\to0\).
In Section~\ref{sec:radius} we rule out \eqref{ray}.

\section{The curvature radius}\label{sec:radius}\runninghead{The curvature radius}

\subsection{Volume and Harnack estimates along a geodesic}\label{transport}
For the geodesic in \eqref{ray} let \(c=2^{-14}b\),
\(D_s=B_g(\gamma(s),cs)\) and \(v_s=|D_s|\).
We need a volume comparison with exponent arbitrarily close to \(d\)
and a lower bound for a positive solution with arbitrarily small
loss in the exponent.

\begin{proposition}\label{transportprop}
Given \(\epsilon,\beta>0\), choose \(H>1\) sufficiently large and
then \(\delta>0\) sufficiently small in \eqref{ray}.
For \(0<s\le1\),
\begin{equation}\label{prop}
 v_s\le H^{d+\epsilon}v_{s/H},\qquad
 \inf_{D_{s/H}}u\ge H^{-\beta}\inf_{D_s}u ,
\end{equation}
where \(u=(1-\Delta_{\mathbb R}+|R|)^{-1}f\) with \(f\ge0\) smooth of compact support
vanishing on \(4D_{s/H}\).
\end{proposition}
Only \eqref{ray} on \([s/H,s]\) is needed. Iteration of the local
Harnack inequality gives a fixed exponent. To obtain \eqref{prop}
for every \(\beta>0\), we first prove an integrated Li--Yau
inequality with the Euclidean coefficient \(d/2\).

\subsubsection{A heat equation with potential}\label{heateq}
To prove Proposition~\ref{transportprop}, we rescale lengths by
\(s^{-1}\) so that the larger parameter is one.
For fixed \(H\), consider a sequence on which the
upper bound for \(A\) tends to zero. Form a chain of balls centered at
parameters \(t_0=1/H,\ t_{j+1}=\min(1,(1+c)t_j)\) with radii \(h_j=ct_j\).
Consecutive centers are at distance at most \(h_j\) and \(\sum_{t_j<1}
h_j\le2\). Normalize the volume of either endpoint ball to one. On each sixfold dilate and its
double the volumes are bounded above and below for fixed \(H\), and \(\int
|R|\to0\) by \eqref{near}. Choose \(\alpha_i\downarrow0\) so slowly that
\(P=|R|/\alpha_i\) still tends to zero in \(L^1\) there. Write
\(P_t^q=\exp(t(\Delta_{\mathbb R}-qP))\), omitting the index \(i\).

Suppose that \(0\le f\le1\) is supported in twice one of the endpoint
balls. We claim that we can choose
\(\alpha_i\ll b_i\ll c_i\ll e_i\ll1\), where the ratio of each term
to its successor tends to zero, so that \(U=P_t^{b_i}f\) satisfies
on each ball of the chain and its sixfold dilate
\begin{equation}\label{LY}
 \int_I\!\int\left(|\nabla\log(U+\lambda)|^2-
       \partial_t\log(U+\lambda)-d/(2t)\right)_+\longrightarrow0
\end{equation}
for every \(\lambda>0\) and compact \(I\Subset(0,\infty)\).

\step{Choice of parameters.}
For \(z=P_t^q f,\ q\ge\alpha_i\), the spectral theorem, positivity and
\eqref{graph} yield on such time intervals
\begin{equation}\label{heatnorms}
 \|z\|_1+\|z\|_\infty+\|\partial_t^jz\|_2+
 \|\Delta_{\mathbb R} z\|_2+\|qPz\|_2+\|\nabla^2z\|_2+
 \||\nabla z|^2/z\|_2+\int qP|\nabla z|^2\le C_{I,j}.
\end{equation}
If the initial function is nonzero, strict positivity at positive
time makes the quotient well defined. The estimate is immediate
when the initial function vanishes identically. For the Hessian term
integrate the Bochner formula and use \(|R|\le qP\). For the quotient
use the divergence calculation in \eqref{quotient} with expanding
cutoffs. Truncation of the energy shows that the semigroups are
sub-Markovian. Testing the resolvent equations with the positive part
of the difference and using the exponential formula shows that
\(P_t^q f\) decreases as \(q\) increases.

Select the parameters simultaneously for \(f\) and for nonnegative cutoffs of fixed width
\(h\) on the chain balls. For this finite list \(\mathcal F\), use the
decreasing function
\[
       \mathcal E_i(q)=\sum_{h\in\mathcal F}\int_0^\infty
                          e^{-t}\|P_t^q h\|_2^2\,dt .
\]
It is uniformly bounded for fixed \(H\). Divide
\([\alpha_i^{3/4},\alpha_i^{1/4}]\) into
\(\lfloor\sqrt{|\log\alpha_i|}\rfloor\) equal logarithmic intervals. Take
\(b_i,c_i,e_i\) at the two endpoints and logarithmic midpoint, in increasing
order, of an interval on which \(\mathcal E_i\) decreases least. By monotonicity the integrated
squared \(L^2\) difference between any two of these flows is at most that
decrease, hence is \(o(1)\). Time derivative bounds give convergence of the
differences to zero uniformly on compact time intervals, also for the first
derivatives by difference quotients. If \(z,z'\) correspond to successive parameters
\(q,q'\), then
\[
 \int qPz^2\le \|qPz\|_2\|z-z'\|_2+(q/q')\|z\|_2\|q'Pz'\|_2=o(1).
\]

\step{Estimates for the potential terms.}
Fix \(t,\sigma>0\), \(0\le\psi\le P_\sigma^{c_i}h\), and for \(0<r<t\) put
\[
 u=P_{t-r}^{b_i}f,\quad v=P_r^{c_i}\psi,\quad w=u+\lambda,\quad
 Z=|\nabla u|^2/w,\quad Q=b_iPu,\quad W=c_i Pv.
\]
On compact interior \(r\)-intervals \(\int Wv=o(1)\) by domination and
\(\int v Q^2\le (b_i/c_i)\|Q\|_2\|W\|_2=o(1)\).
Also for fixed \(3/4<\theta<1\) and \(\Phi(Z)=(1+Z)^\theta-1\),
\begin{equation}\label{twoerr}
                  \int W\Phi(Z)=o(1).
\end{equation}
To prove \eqref{twoerr} we first estimate a function of \(\nabla u\)
that grows linearly for large \(|\nabla u|\).
Let \(F=(1+|\nabla u|^2)^{1/2}-1\). Its \(L^2,L^4\) norms and gradient in
\(L^2\) are bounded. Choose \(0\le\eta\le1\) equal to one below
\(a_\varepsilon>0\), zero above \(\varepsilon^4\), with \(|s\eta'|\le
C\varepsilon^2\). On \(v\ge a_\varepsilon\), \(F\le\varepsilon
F^2+(\varepsilon a_\varepsilon)^{-1}v\). For the remaining integral use
\(W=\Delta_{\mathbb R} v-\partial_rv\) against \(\eta(v)F\). The spatial terms are
\(O(\varepsilon)\), since \(\int_{v\le\varepsilon^4}|\nabla v|^2\le
\varepsilon^2\||\nabla v|^2/v\|_2\|v\|_1^{1/2}\) and the term with \(\eta'\)
is bounded by \(C\varepsilon^2\int F|\nabla v|^2/v\). For the time term,
\(v(r+\varepsilon)\ge0\) gives
\(-\partial_r v\le v/\varepsilon+\varepsilon|E|\) with \(\|E\|_2\le C\) by
the second time derivative estimate. On the support of \(\eta\),
\(v/\varepsilon\le\varepsilon\sqrt v\). Thus \(\limsup\int WF\le
C\varepsilon\) and \(\int WF\to0\). Now choose a new, independent
\(\varepsilon\). The bound \(\Phi(Z)\le
C_{\varepsilon,\theta,\lambda}F+\varepsilon|\nabla u|^2\) and the uniform
\(L^2\) bounds for \(W,|\nabla u|^2\) prove \eqref{twoerr}.

\step{Integrated Bochner calculation.}
Work on \(0<\tau\le r\le T<t\), with \(A=T-r,\ J=\partial_r u=Q-\Delta_{\mathbb R} u\).
The identity
\[
 (\Delta_{\mathbb R}+\partial_r)Z=2w|\nabla^2\log w|^2+
 \frac{2\Ric(g_{\mathbb R})(\nabla u,\nabla u)+2\langle\nabla Q,\nabla u\rangle-QZ}{w}
\]
follows by the product rule. Differentiate \(\int v\Phi(Z)\) and move
\(\Delta_{\mathbb R} v\) to \(\Phi(Z)\). The Hessian term is at least \(2(\Delta_{\mathbb R}
u-Z)^2/(dw)\) before multiplication by \(\Phi'\). By \eqref{heatnorms} the absolute value of the Ricci term is at most
\(C_\lambda\alpha_i/b_i\). To remove \(\nabla Q\), integrate by parts
against \(v\Phi'(Z)\nabla u/w\). Each resulting integral is \(o(1)\) by
Cauchy--Schwarz and \(\int vQ^2=o(1)\), using
\[
 \int |\nabla v|^2|\nabla u|^2/v\le C,\qquad
 |\nabla\Phi'(Z)|\,|\nabla u|\le C_\lambda(|\nabla^2u|+|\nabla u|^2).
\]
The remaining absorption term is \eqref{twoerr}. The concavity error is
\(O_\lambda(1-\theta)\) since
\(|\Phi''|\,|\nabla Z|^2\le C_\lambda(1-\theta)(|\nabla^2u|^2+|\nabla u|^4)\).
All integrations can first use expanding cutoffs. The flux errors vanish by
\eqref{heatnorms} and \(|\nabla Z|\le C_\lambda(|\nabla
u||\nabla^2u|+|\nabla u|^3)\).

Now \(2A^2(\Delta_{\mathbb R} u-Z)^2/(dw)\ge 2A(Z-\Delta_{\mathbb R} u)-dw/2\).
Using \(0\le1-\Phi'\le(1-\theta)(1+Z)\) and \(0\le
Z-\Phi\le(1-\theta)(Z+Z^2)\) gives
\[
 \frac{d}{dr}\int A^2v\Phi(Z)\ge
 2A\int vJ-\tfrac d2\int vw-o(1)-C_{\lambda,\tau,T,t}(1-\theta).
\]
Here \(-2A\int vQ=o(1)\) by \(\int vQ^2=o(1)\). Replace
\(P_{t-r}^{b_i}f\) and its time derivative by the terms with parameter
\(c_i\), incurring \(o(1)\) in \(L^2\). Self-adjointness and the semigroup
law give
\[
 \int vu=\int\psi P_t^{c_i}f+o(1)=\int\psi U+o(1),\qquad
 \int vJ=-\int\psi\partial_t U+o(1).
\]
Integrate from \(\tau\) to \(T\), take the limit superior as
\(i\to\infty\), and then let
\(\theta\uparrow1,\ T\uparrow t,\ \tau\downarrow0\). For tests of
uniformly bounded energy \(\int(|\nabla\psi|^2+c_iP\psi^2)\), \(\|v(\tau)-\psi\|_2\le C\sqrt\tau\). The
spectral estimates also give \(L^1\) continuity of \(Z\) at \(r=0\)
uniformly in \(i\). Indeed, the \(L^2\) difference of the gradients is
\(O(\tau)\) by the spectral theorem, and the denominator difference pairs
with the bounded \(L^2\) norm of the gradient square. In the term containing
\(\lambda\), use \(\int v\le\int\psi\). We obtain
\[
 \limsup_i\int\psi\,D_t\le0,\qquad
 D_t=\frac{|\nabla U|^2}{U+\lambda}-\partial_tU-\frac d{2t}(U+\lambda).
\]
To take the positive part, set \(Z_0=|\nabla U|^2/(U+\lambda)\) and replace
it in \(D_t\) by \(\min(Z_0,M)\), giving \(D_t^M\). Test with
\(\psi=P_\sigma^{c_i}h\min(1,(D_t^M)_+/\epsilon)\).
For fixed \(M,\epsilon,\sigma\) its energy is bounded. Indeed, \(|\nabla
U|\le\sqrt{(1+\lambda)M}\) wherever the truncated quotient is
differentiated, and \(\nabla\partial_t U\) is bounded in \(L^2\) by spectral
calculus. The potential part is controlled by domination. The difference between the desired
integral of \((D_t)_+\) against \(P_\sigma^{c_i}h\) and the truncated integral is at most
\(\epsilon\|h\|_1+\int Z_0^2/M\). Send \(\epsilon\downarrow0\) and
\(M\to\infty\). Lastly \(\|P_\sigma^{c_i}h-h\|_2\le C\sqrt{\sigma}\) by the
local smallness of \(P\), and \(\|(D_t)_+\|_2\le C\). Take \(h=1\) on the
ball and divide by \(U+\lambda\). Dominated convergence in time proves
\eqref{LY}.

\subsubsection{Comparison of logarithmic averages}
Take initial data equal to one on an endpoint ball of radius \(a\),
supported in its
double. For \(v=\log(U+\lambda)\), testing \(\partial_tv\ge\Delta_{\mathbb R} v+|\nabla
v|^2-b_iP\) against a normalized squared cutoff inside the end ball gives
\(\int v(a^2)\,d\pi\ge-C-o(1)\), by completing the square. Indeed, for
\(d\pi=\xi^2dV/\int\xi^2dV\) the two spatial terms have sum bounded below by minus
\(\int|\nabla\xi|^2/\int\xi^2\le C/a^2\), and the initial logarithm is
nonnegative on the support. Write \(\pi\) for such a probability density on
any ball of the chain and \(\pi_*\) for normalized volume on a sixfold ball
containing two consecutive balls. The Poincar\'e inequality and volume doubling give
\[
 |\pi(v)-\pi_*(v)|\le C h_j\pi_*(|\nabla v|^2)^{1/2}.
\]
Interpolate from \(\pi\) to \(\pi_*\) by \((1-\sigma^2)\pi+\sigma^2\pi_*\),
with \(\sigma\) linear from zero to one over half a time step of length
\(\ell_j\), and reverse to the next density. By \eqref{LY} the derivative of
the moving average of \(v+(d/2)\log t\) is bounded below, up to an error
tending to zero in \(L^1\), by
\(\sigma^2Y^2-C|\sigma|h_jY/\ell_j\ge-C'h_j^2/\ell_j^2\),
\(Y^2=\pi_*(|\nabla v|^2)\). A fixed number of comparable enlargements
permits normalized volume at the last endpoint. For final time
\(t\in[1,2]\), take \(\ell_j=(t-a^2)h_j/\sum h_k\), including the endpoint
adjustment in the sum. Thus \(\sum h_j^2/\ell_j=(\sum h_j)^2/(t-a^2)\) is
bounded independently of \(H\). The contribution of the logarithmic term
is exactly \((d/2)\log(t/a^2)\). Jensen's inequality and then
\(\lambda\downarrow0\) yield for \(1\le t\le2\)
\[
 \liminf_i\av_{D_{\rm end}} U(t)\ge c_1 a^d ,
\]
where \(D_{\rm end}\) is the ball at the opposite endpoint and
\(c_1\) is independent of \(H\). Starting at the smaller ball and using mass
contraction gives \(v_s/v_{s/H}\le C H^d\) for sufficiently small
\(\delta\). This proves the first inequality in \eqref{prop} once
\(H^\epsilon>C\).

Starting at the larger ball, halving all radii and subdividing the chain again, then
integrating against \(e^{-t}dt\) gives, in the units of \(s\), for any fixed
\(H\) and \(q_0\ge1\), some \(q\ge q_0\) and \(0\le\varphi\le1\) supported
in \(D_s\) such that
\begin{equation}\label{aux}
 v=(1-\Delta_{\mathbb R}+q|R|)^{-1}\varphi,\qquad
       \av_{\frac12D_{s/H}}v\ge c_2>0.
\end{equation}
Indeed, otherwise the preceding sequence with \(q=b_i/\alpha_i\to\infty\)
contradicts Fatou's lemma. The constant \(c_2\) is independent of \(H\). For
\(a_0=\inf_{D_s}u\), the positive part of \(a_0v-u\) vanishes on
\(\supp\varphi\). Testing the difference of the two equations with this positive part gives
\(u\ge a_0v\), since the rescaled potential for \(u\) is \(s^2+|R|\le1+q|R|\).

Now \(u\) solves the homogeneous equation on \(4D_{s/H}\).
Lemma~\ref{iteration} gives \(\inf_{D_{s/H}}u\ge c_3 a_0\) with \(c_3\)
independent of \(H\). Take \(H^{-\beta}<c_3\) before choosing \(\delta\).
This proves \eqref{prop}. \hfill\qedsymbol

\subsubsection{The case of complex dimension two}\label{four}
Suppose \(n=2\). To exclude \eqref{ray}, we use \eqref{aux} and
a gradient estimate with exponent greater than four. If \(v\) is
as in \eqref{aux} and \(q\ge1\), then
\begin{equation}\label{highergrad}
 \int |\nabla v|^{4+\sigma}\le C\int\varphi^2
\end{equation}
for some \(\sigma>0\) independent of \(q\). Set \(G=|\nabla v|^2\)
and repeat the proof of \eqref{separate} with
\(H=(g/n-q\Ric(g))/2\), \(V=\tr_g H=(1+q|R|)/2\)
and weight \(\psi^2\). The two integrations by
parts produce errors bounded by
\(C\int|\psi\nabla\psi|\sqrt G(|\ddc v|+|\Delta_g v|+Vv)\).
Absorb these errors by Cauchy--Schwarz. Integrate the Bochner formula
as in \eqref{sob}, bounding the curvature term by \(C VG\), and use
the divergence calculation in \eqref{quotient}. This gives
\[
 \int\psi^2\{|\nabla^2v|^2+(G/v)^2+VG\}
 \le C\int(\psi^2\varphi^2+|\nabla\psi|^2G).
\]
Use \(\psi=\chi(1+G/(1+\tau G))^\gamma\). The logarithmic derivative in
\(G\) is at most \(\gamma/G\), so the differentiated weight contributes at most
\(C\gamma^2\int\psi^2|\nabla^2v|^2\) and is absorbed. For fixed \(\tau>0\)
expand the cutoff to one, then let \(\tau\downarrow0\). Since
\(v,\varphi\le1\) and \(\int G\le C\int\varphi^2\), Young's inequality gives \eqref{highergrad}
with \(\sigma=4\gamma\) for sufficiently small \(\gamma\).

Write \(z=z_i\) and \(r=r_i\) as in \eqref{ray}. Normalize
\(v_1=1\) and choose \(\epsilon<\sigma\) in \eqref{prop}.
Iteration gives \(v_s\ge C_H^{-1}s^{d+\epsilon}\) for \(r\le s\le1\).
For the last step we compare volumes along a chain of overlapping
balls whose number depends only on \(H\) and \(c\). For \(r\le s\le h\) set
\(J_s=B(\gamma(\min(s,2(s-r))),cs)\). When \(s<2r\) the bound \(r_g\ge r/5\)
allows a bounded chain comparing their volumes with \(v_s\). Thus the Poincar\'e inequality
and \eqref{highergrad} give mean oscillation of \(v\) on each ball at most
\(Cs^{1-(d+\epsilon)/(4+\sigma)}\). The same bound holds for the difference
of the averages on \(J_s\) and \(J_{(1-c/8)s}\), both contained in \(2J_s\).
Use \eqref{aux} from radius one to a small fixed \(h\). For large \(i\) we
have \(h>2r\), so doubling and positivity give \(\av_{J_h}v\ge c_4>0\), with
\(c_4\) independent of \(h\). The sum of the oscillations is bounded by a
constant times \(h^{1-(d+\epsilon)/(4+\sigma)}\). Choose \(h\) to make this
less than \(c_4/2\), giving \(\av_{J_r} v\ge c_4/2\) with mean oscillation
tending to zero there. Here \(H,\delta\) for volume comparison are fixed
first. To obtain \eqref{aux} with arbitrarily large \(q_0\) on \([h,1]\),
use \(A(p_i)\to0\) and the bounded chain in \eqref{near} on that fixed
interval.

On \(J_r\), \(\xi=(cr)^2 |R|\) has mean bounded below by iterating \eqref{same} and
\(A(z)=\delta\), and bounded second moment. Since \(0\le v\le1\), Cauchy--Schwarz
gives \(\av_{J_r}\xi v\ge c_\delta>0\). Testing the equation with a cutoff
on \(2J_r\) now gives
\(q c_\delta\le C(r^2+r\av_{2J_r}|\nabla v|)\le C'\), contrary to arbitrary
\(q_0\). This excludes \eqref{ray} when \(n=2\).

\subsection{The critical estimate in higher dimensions}\label{critical}
Suppose now that \(n\ge3\). Set \(V=1+|R|\) and
\(\mathcal L=-\Delta_{\mathbb R}+V\). We shall use the estimate
\eqref{weighted} for two solutions
\begin{equation}\label{twosolutions}
 \mathcal L u=f,\qquad \mathcal L G=F,
\end{equation}
where \(f,F\in C_c^\infty(X)\) are nonnegative, neither vanishes
identically, and \(f\le1\). We use the Friedrichs extension of
\(\mathcal L\). By the maximum principle and semigroup contraction,
\(u,G\) are positive, bounded and integrable, with \(u\le1\).
In Section~\ref{exclusion} we choose \(F\) supported near
\(\gamma(0)\) with small integral. A small power of \(G\) in the
weight in \eqref{weighted} allows us to use this smallness.

\subsubsection{An integral estimate on the contact set}
We first prove
\begin{equation}\label{moment}
 \|Vw\|_n\le C\|b\|_n\qquad
 (0\le w,b\in L^n,\quad \mathcal Lw\le b).
\end{equation}
It suffices to prove the estimate for \(w=\mathcal L^{-1}b\) with \(b\) smooth, nonnegative and compactly supported.
Indeed, the inverse has norm at most one on \(L^n\), and comparison follows
by testing with truncated powers of the positive part of the difference.
More precisely, for \(z=(w-\mathcal L^{-1}b)_+\), the distributional
inequality gives \(\Delta_{\mathbb R} z\ge Vz\) by \cite[Proposition~4.1]{PVV}. Thus
\(z\in W^{1,2}_{\rm loc}\) by \cite[Theorem~3.1]{PVV}. For a compactly
supported cutoff \(\chi\), test with \(\chi^2 z\min(z,J)^{n-2}\), which is
admissible by nonnegative Sobolev approximation. The derivative of the
truncated factor has favorable sign. Cauchy's inequality gives
\[
 \int\chi^2 V z^2\min(z,J)^{n-2}
 \le C\|\nabla\chi\|_\infty^2\int z^n .
\]
Let \(J\to\infty\) and use expanding cutoffs with
\(\|\nabla\chi\|_\infty\to0\) to obtain \(z=0\). Approximation of the data
and Fatou's lemma complete the reduction.

In terms of the complex Laplacian, consider
\begin{equation}\label{dircontact}
 (-\Delta_g+\lambda+t|R|)u=b,\qquad \lambda,t>0,
\end{equation}
on a relatively compact smooth domain with zero Dirichlet boundary
values. We prove
\begin{equation}\label{contact}
                 \int (tu)^n \big(-\Ric(g)\big)^n\le n^{-n}\int b^n\,dV .
\end{equation}
The solutions on an increasing sequence of such domains, extended
by zero, converge to the global solution by the variational
characterization of the inverse.

Scale the data so that \(u\le1\) and let \(f_0\) be its continuous
extension by zero. We shall use only contact points at which
\(f_0>0\). Given \(\varepsilon,\delta>0\), completeness gives a smooth
compactly supported cutoff \(0\le\xi\le1\), equal to one near the
closure of the domain, with
\(16d\xi\wedge d^c \xi\le\varepsilon t\delta g\). On
\(\Omega=\{\xi>0\}\) put
\(F_0=\xi^{-4},\ H=tF_0(-\Ric(g)+\varepsilon g)\). Then \(d\log F_0\wedge d^c \log F_0\le\delta H\).
There is a continuous \(v\) with zero boundary values satisfying
\begin{equation}\label{obstacle}
 -1\le v\le-f_0,\qquad \ddc v-vH\ge0,\qquad
            (\ddc v-vH)^n=0\quad\text{where }v<-f_0.
\end{equation}
To prove \eqref{obstacle}, apply Perron's method \cite[Theorem~4.1]{CIL} to
\(\max\{v+f_0,\lambda_{\max}(vH-\ddc v)\}=0\).
A lower barrier is \(\max\{-1,-C\xi^6\}\) for \(C\) large,
since \(\ddc\xi^6=O(\xi^4)g\) and \(\xi^6H\ge
t\varepsilon\xi^2g\). Zero is an upper barrier. Comparison is local at a
positive maximum of a subsolution minus a supersolution. Localize by a small
quadratic penalty and double variables with \(|x-y|^2/(2a)\) in a chart. The
matrix inequality of \cite[Theorem~3.2]{CIL} on equal vectors and their
complex rotations compares the two complex Hessians up to the localization error. The
supersolution at the second point lies strictly below the
obstacle. Thus in some unit complex direction the difference of the two
values times \(H\) is bounded by that error plus \(o(1)\) from continuity of
\(H\). Let \(a\downarrow0\) and then remove the penalty, contradicting
\(H>0\). Local lifting and comparison give a continuous envelope. The Levi
inequality holds distributionally by freezing a constant upper majorant of
\(-vH\) and applying the plurisubharmonic test criterion \cite[Theorem~1.1]{HLlinear}.

On a ball compactly contained in \(\{v<-f_0\}\), approximate \(-vH\) from below by
smooth forms \(\alpha_j\) within \(j^{-1}\ddc |z|^2\). Solve
\((\ddc v_j+\alpha_j)^n=j^{-n}(\ddc |z|^2)^n\) with smooth boundary values within
\(1/j\) of \(v\), using \cite[Theorem~1.1]{GL} and a large quadratic
subsolution. On the ball \(\{|z|<r\}\) we claim that
\[
 v+3j^{-1}(|z|^2-r^2)-1/j\le v_j\le v+1/j .
\]
For the upper bound, a positive interior maximum of \(v_j-v-1/j\) would
touch \(v\) from below by a translate of \(v_j\), whose Levi form plus
\(-vH\) is positive definite. This contradicts the supersolution inequality. A violation of
the lower bound gives an upper test for \(v\), forcing
\(\ddc v_j+\alpha_j\ge2j^{-1}\ddc |z|^2\), contrary to the determinant. Adding one
fixed large quadratic potential makes all functions plurisubharmonic.
Bedford--Taylor continuity \cite[Proposition~2.3]{BT}, applied after expansion, gives the
asserted vanishing. The same expansion works with uniformly convergent
continuous coefficients since the positive mixed measures have locally
bounded mass.

Write \(w=-v,\ P=wH,\ E=P-\ddc w\). For integration by parts use smooth
approximations \(w+\tau\le w_\tau\le w+2\tau\), \(w_\tau H-\ddc w_\tau>0\).
Indeed, apply Richberg approximation \cite[Theorem~1.2]{HLP} to \(v\) with background
\((w+\tau)H\), then subtract \(2\tau\). Locally a constant form strictly
between \(wH\) and \((w+\tau)H\) permits convolution after adding a
quadratic potential. A small multiple of \(r^2-|z|^2\) and a downward shift
give the local strict approximants above \(v\) on the prescribed compact set
and below it on the boundary, as required for gluing.

Let \(0\le\chi\le1\) be smooth, nondecreasing and zero near the
origin. Set \(J_j=\int\chi(w)P^{n-j}E^j\) for \(0\le j\le n\),
first using the smooth approximants with \(\tau\) small, so that the
integrands have compact support in \(\Omega\). For real functions
\(a,b\), write
\begin{equation}\label{polar}
 [da,db]=\tfrac12(da\wedge d^cb+db\wedge d^ca).
\end{equation}
This is the polarization of \(da\wedge d^ca\). For \(j<n\) put
\(k=n-1-j\), \(T=P^k E^j\). Stokes' theorem gives
\[
 \begin{aligned}
 J_j-J_{j+1}
 &=-\int\chi'\,dw\wedge d^cw\wedge T\\
 &\quad-\int\frac{\chi}{w}\big(dw\wedge d^cw+w[dw,d\log F_0]\big)
                \wedge(kT+jP^{k+1}E^{j-1}).
 \end{aligned}
\]
This uses \(dP=dE=P\wedge(d\log w+d\log F_0)\) wherever \(\chi\ne0\). Terms
with coefficient zero are omitted. Completing the square bounds the
form in the first parentheses from below by \(-\delta wP/4\). Hence \(J_j-J_{j+1}\le
n\delta\max_lJ_l/4\) and
\((1-n^2\delta/4)J_0\le J_n\). Pass to the continuous limit by the same
local expansion.

By \eqref{obstacle}, the measure defining \(J_n\) is supported on \(w=f_0>0\), where \(f_0\) is smooth and
\(P-\ddc f_0\ge0\) by upper contact. There
\(\tr_g(P-\ddc f_0)\le b-\lambda u+nt\varepsilon u\).
To justify determinant comparison on the contact set, fix a point and freeze
a constant form \(J>P\) just above \(P\) there. Shrinking the ball gives
\(J-\ddc f_0>0\) and
\((J-\ddc f_0)^n\le(n^{-n}(b+nt\varepsilon u)^n+\sigma)g^n\) for any prescribed
\(\sigma>0\). The functions \(\max(v+a,-f_0)\) have nonnegative Levi form
after adding a potential for \(J\). They equal \(v+a\) on a neighborhood of
contact and converge uniformly to \(-f_0\) as \(a\downarrow0\). Testing with
nonnegative continuous functions and using \cite[Proposition~2.3]{BT} bounds the contact
restriction of \(E^n\) by \((J-\ddc f_0)^n\). A partition of unity and
\(\sigma\downarrow0\) give the desired bound. On the left \(w\ge f_0\). Let
\(\chi\uparrow1\) on the positive axis, then
\(\delta,\varepsilon\downarrow0\) in that order. This proves
\eqref{contact}. By \eqref{pinch},
\(\big(-\Ric(g)\big)^n\ge\kappa^n|R|^n g^n\).
Taking \(\lambda=t=1/2\) and replacing \(b\) by \(b/2\) in
\eqref{dircontact} therefore gives
\(\||R|\mathcal L^{-1}b\|_n\le C\|b\|_n\).
Together with \(L^n\) contraction this proves \eqref{moment}.

\subsubsection{A Bochner identity for the logarithms of the solutions}
For the solutions of \eqref{twosolutions}, put
\[
  \begin{gathered}
 h=\log G,\quad \ell=\log u,\quad x=\Gamma(h),\quad y=\Gamma(\ell),\\
 r=\Delta_g h+x=(V-F/G)/2,\quad P=V+f/u .
 \end{gathered}
\]
Let \(m=n-2,\ a=2n-2,\ \nu=(d-2)^{-1}\).
Choose \(\alpha_0>0\) sufficiently small in terms of \(n,\kappa\).
For \(0<\alpha_1\le \alpha_0\) we use the weight
\begin{equation}\label{logweight}
 W=u^a e^{\Phi(h)},\qquad 0<\alpha_1\le \alpha=\Phi'\le \alpha_0,\qquad
 -\alpha^2/(4n)\le \alpha'\le0,\quad |\alpha''|\le \alpha^3.
\end{equation}
Here the primes denote differentiation with respect to \(h\). The derivative \(\Phi'\) is \(\alpha_1\) above a prescribed threshold and \(\alpha_0\)
sufficiently far below it. Rescaling the argument of a smooth decreasing cutoff gives these
bounds. Put \(M=W\alpha^{n-1},\ q=\alpha+(n-1)\alpha'/\alpha\), so \(3\alpha/4\le q\le
\alpha,\ |q'|\le2n\alpha^2\). Constants in the estimates below are independent of
\(\alpha_1\) and the threshold.

For a smooth function \(v\), set \(z=\Gamma(v)\) and
\begin{equation}\label{gamma2}
 \Gamma_2(v)=\tfrac12\Delta_g z-\Gamma(\Delta_g v,v),\qquad
 \mathcal B_v=\Gamma_2(v)+\tfrac12|R|z .
\end{equation}
By the real Bochner formula and \eqref{pinch},
\(4\mathcal B_v\ge|\nabla^2v|^2\) and
\(\Gamma(z)\le4z\mathcal B_v\).
We use repeatedly the integrated identity
\begin{equation}\label{boch}
 \int \phi\mathcal B_v=\int\{\phi((\Delta_g v)^2+|R|z/2)
                   +\Delta_g v\,\Gamma(\phi,v)-\Gamma(\phi,z)/2\}.
\end{equation}
In particular testing with \(\phi=\zeta^2 z^m\) and integrating the
divergence of \(\phi z\nabla v/v\) for \(v>0\) gives
\begin{equation}\label{joint}
 \int \zeta^2 z^m\{(z/v)^2+\mathcal B_v\}
 \le C\int z^m\{\zeta^2((\Delta_g v)^2+|R|z)+z\Gamma(\zeta)\}.
\end{equation}
Indeed, in \eqref{boch} the derivative of \(z^m\) contributes at most
\(mz^m(\Delta_g v)^2/2\) by retaining \(-\Gamma(z)/2\). In the second identity the
cross terms after division by \(\zeta z^{m/2}z/v\) are bounded by \(C
z^{m/2}(|\zeta \Delta_g v|+|\zeta|\sqrt{\mathcal B_v}+\sqrt{z\Gamma(\zeta)})\). This
proves the estimate by Cauchy--Schwarz. With \(v=u,\ \zeta=\chi^n\) for expanding
cutoffs of bounded gradient, Young's inequality absorbs half the first term,
leaving
\(C\int u^{n-2}(Vu+f)^n<\infty\) by \eqref{moment}. Thus \(\int u^a
y^n<\infty\).

To estimate the Hessian terms in \eqref{boch}, introduce the
symmetric tensor \(T_h\) and the one-form \(\omega\) given by
\[
 T_h=\nabla^2h-2\nu\,dh\otimes dh+2\nu xg_{\mathbb R},\qquad
 \omega=T_h(\nabla h,\cdot)=dx-2\nu x\,dh .
\]
Let \(s=T_h(e,e)/2\) for the unit gradient direction \(e\) (any unit vector
at a critical point). Then \(\tr T_h=2r,\ \Gamma(x,h)=2x(s+\nu x)\). Put
\[
 E_0=\tfrac14\big(|T_h|^2+(\Ric(g_{\mathbb R})+|R|g_{\mathbb R})(\nabla h,\nabla h)\big),
 \qquad E=x^m E_0+\tfrac m4 x^{m-1}|\omega|^2 .
\]
In particular \(r^2\le dE_0,\ s^2\le E_0\). The two identities needed in the
expansion are
\[
 E_0=\mathcal B_h-2\nu\Gamma(x,h)+2\nu x\Delta_g h+d\nu^2 x^2,\quad
 |\omega|^2/4=\Gamma(x)/2-2\nu x\Gamma(x,h)+2\nu^2 x^3 .
\]

Let \(D_0\) be a weight with \(d\log D_0=q\,dh+a\,d\ell\). Use \eqref{boch}
with \(\phi=\zeta^2D_0x^m\), writing \(\Delta_g h=r-x\) and using
\[
 -\int x\Gamma(\phi,h)=\int\phi\{x(r-x)+\Gamma(x,h)\}.
\]
With \(C(v)=2r\Gamma(v,h)-\Gamma(v,x)\) we obtain
\begin{align}
 \int\zeta^2 D_0\mathcal A
 &=\int D_0x^m\{\zeta^2(|R|x/2+a C(\ell)/2)+\zeta C(\zeta)\},\label{square}\\
 \mathcal A&=x^m\{\mathcal B_h-(1-q/2)\Gamma(x,h)-r((q-1)x+r)\}\notag\\
           &\quad +m x^{m-1}\{\Gamma(x)/2-r\Gamma(x,h)\}.\notag
\end{align}
Substituting the expressions for \(E_0\) and \(|\omega|^2/4\), using \(d-4=2m\), rewrites \(\mathcal
A\) as
\begin{equation}\label{squarelower}
 E+x^m\{\nu q x^2+qx(s-r)-(d-4)rs-r^2\}
 \ge \tfrac12(E+\nu qx^n)-C_d x^m r^2
\end{equation}
when \(0<q\le\nu/4\), by Young's inequality and \(s^2\le E_0\).

\step{Justification at infinity.}
First take \(D_0=u^a G^{\alpha_0}\) and \(q=\alpha_0\). The bound
\(|C(v)|\le C\sqrt{x\Gamma(v)}(\sqrt{\mathcal B_h}+|r|)\) and \(\mathcal
B_h\le 2E_0+7x^2+r^2\) allow absorption in \eqref{square} using \eqref{squarelower}. More explicitly
take \(\zeta=\chi^n\), put \(X=\chi^2x,\ Z=1+|R|+|r|+y\), and apply Cauchy--Schwarz
first to the Hessian factors. The remaining terms are bounded by
\(C_{\alpha_0}D_0(X^{n-2}Z^2+X^{n-1}Z)\), which is bounded by an arbitrarily small
multiple of \(D_0 X^n\) plus \(C D_0Z^n\). The latter is integrable by
\eqref{moment}, the estimate for \(u^ay^n\), and compact support of \(F\).
Fatou's lemma gives \(\int D_0(x^n+x^m\mathcal B_h)<\infty\). For integrability
only, \(W,M\le C_\Phi D_0\).

We also have \(\int W(x+y)^m(\mathcal B_h+\mathcal B_\ell)<\infty\). Add
\eqref{boch} for \(h,\ell\) with common test \(\chi^2 W(x+y)^m\). For
\(z=x+y\), the differentiated power contributes at most \(C m
z^m((\Delta_g h)^2+(\Delta_g \ell)^2)\), by completing the square against \(-\Gamma(z)/2\). The
derivatives of \(\chi^2 W\) are bounded by half the Hessian term plus \(C
W(1+x+y+P+|r|)^n\) by Cauchy--Schwarz. This proves the assertion. In the integrations
below, the terms involving derivatives of the cutoffs are integrable
by the Cauchy--Schwarz and H\"older inequalities, since \(\int W<\infty\).
For example,
\(Wz^{m+1/2}\sqrt{\mathcal B_h}\) is controlled by the two moments just
proved. This permits \(\zeta=1\) in \eqref{square}.

\subsubsection{Estimates for the mixed terms}
Use \(D_0=M\) and abbreviate
\[
 \begin{gathered}
 A=\int ME,\qquad I=\int Mx^{m+1}y,\qquad J=\int Mx^{m+1}V,\\
 B_0=(P+y)^2,\qquad B_*=\int M(x^m+y^m)B_0 .
 \end{gathered}
\]
We prove for every \(\sigma>0\)
\begin{equation}\label{mixed}
 I\le \sigma A+C_\sigma B_* .
\end{equation}
Both weights \(x^m\) and \(y^m\) occur in \(B_*\) because
differentiation of \(x^m\) introduces \(x^{m-1}y\mathcal B_\ell\).
Since \(m\ge1\), we can estimate this term by interpolation between
the two weighted Hessian integrals.

Put \(c=q+2m\nu\), so \(c(1-c)-q'\ge c_*>0\) for sufficiently small \(\alpha_0\)
because \(m\ge1\) and \(2m\nu<1\). Define
\[
 T(v)=\Delta_g \ell\,\Gamma(v,\ell)-\Gamma(v,y)/2+cy\Gamma(v,h)/2,\qquad
 Z_1=xy+\mathcal B_\ell+B_0 .
\]
Extend \(T\) linearly to covectors, so \(T(dv)=T(v)\). Then \(|T(v)|^2\le
C\Gamma(v)yZ_1\). In \eqref{boch} for \(\ell\) add the integral of
\(\operatorname{div}(c\phi y\nabla h)/4\), and use \(\phi=Mx^m\). Expanding
\(d\phi-c\phi\,dh=a\phi\,d\ell+m Mx^{m-1}\omega\) gives
\begin{equation}\label{mixedid}
 \begin{aligned}
 &\int\phi\{\mathcal B_\ell+\tfrac12(c(1-c)-q')xy\}\\
 &\quad=\int\phi\{(\Delta_g \ell)^2+|R|y/2+c\,\Delta_g \ell\,\Gamma(h,\ell)
                              +cyr/2+aT(\ell)\}\\
 &\qquad{}+m\int Mx^{m-1}T(\omega).
 \end{aligned}
\end{equation}
Let \(K=\int M x^m\mathcal B_\ell\) and \(K'=\int M y^m\mathcal B_\ell\).
Since \(r^2\le dE_0\), the first integral on the right of \eqref{mixedid} is bounded in absolute value by \(\varepsilon(A+I+K)+C_\varepsilon B_*\).
For the last term, Cauchy--Schwarz and the term involving
\(|\omega|^2\) in \(E\) give the bound
\[
 \varepsilon A+C_\varepsilon\int M x^{m-1}yZ_1
 \le\varepsilon A+C_\varepsilon\{\tau K+C_\tau(K'+B_*)\}.
\]
Indeed, \(x^{m-1}y\cdot xy=x^my^2\) already occurs in \(B_*\). Only the term
with \(\mathcal B_\ell\) needs \(x^{m-1}y\le\tau x^m+C_\tau y^m\). To bound
\(K'\), take \(\phi=My^m\) in \eqref{boch}. The derivative of \(y^m\) is
absorbed against its own negative square as in \eqref{joint}. The terms from
\(d\log M\) contribute at most
\[
 K'/2+C\int M y^m\{(\Delta_g \ell)^2+|R|y+y^2+xy\}.
\]
Since \(|\Delta_g \ell|\le P+y\) and \(xy^{m+1}\le(x^m+y^m)y^2\) for \(m\ge1\), this
gives \(K'\le C B_*\). Choose \(\varepsilon\) small compared with \(c_*\)
and \(\sigma\), then \(\tau\) small enough to absorb \(K\). This proves
\eqref{mixed}.

\step{An estimate for \(J\).}
For the pairing \(Q\) in \eqref{pairing} and the polarization
\eqref{polar}, set
\[
 K_h(v)=Q(-\Ric(g),[dv,dh]),\qquad
 H_h=\ddc h-2\nu\,dh\wedge d^ch+2\nu xg .
\]
We also view \(K_h\) as a linear function of covectors, so that
\(K_h(dv)=K_h(v)\). We have \(\tr_g H_h=r\) and
\(|H_h|^2\le2E_0\), since \(H_h\) is the Hermitian part of \(T_h\)
and its complex squared norm is at most \(|T_h|^2/2\).
By \eqref{pinch}, \(K_h(h)\le(1-\kappa)|R|x\).
Integrate by parts against \(Mx^m\) first for \(\Delta_g h\), then
for \(Q(-\Ric(g),\ddc h)\), using the closedness of \(\Ric(g)\).
Substitution of \(dx=\omega+2\nu x\,dh\) gives
\begin{align*}
 &\int Mx^m\{(2\nu-q)x+x|R|-(1+q)K_h(h)\}\\
 &\qquad =\int Mx^m\{r+Q(-\Ric(g),H_h)+a\Gamma(\ell,h)+aK_h(\ell)\}\\
 &\qquad\quad +m\int Mx^{m-1}\{\langle\omega,dh\rangle/2+K_h(\omega)\}.
\end{align*}
If \(\alpha_0\le\min(\nu/4,\kappa/2)\), the left side is at least
a fixed positive multiple of \(J\). On the right use the estimate
\(|Q(-\Ric(g),H_h)|\le C|R|\sqrt{E_0}\), the bound on \(\omega\), and
Cauchy--Schwarz to obtain
\begin{equation}\label{Jbound}
 J\le\sigma(A+I)+C_\sigma\int Mx^mV^2 .
\end{equation}

Finally add the integral of \(\operatorname{div}(Mx^{m+1}\nabla \ell)/2\) to
the right of \eqref{square}. Since \(a/2=m+1\), the term involving \(\Gamma(x,\ell)\)
cancels exactly. Use \(\Delta_g \ell+y\le V/2\) and
\(qx|\Gamma(\ell,h)|\le\nu q x^2/4+Cxy\). We obtain
\[
 A+\int Mq x^n\le C\Big(I+J+\int Mx^m r^2\Big).
\]
Apply \eqref{mixed} and \eqref{Jbound} with small \(\sigma\). Absorb
\(I,J\) by substitution and move the resulting small multiple of \(A\) to
the left. With \(D_*=P+y+F/G\), the right side is now at most \(C\int M(x^m
D_*^2+D_*^n)\). The inequality
\(\alpha^{n-1}x^{n-2}D_*^2\le\varepsilon(\alpha x)^n+C_\varepsilon \alpha^{n/2}D_*^n\) gives
\begin{equation}\label{small}
 \int W(\alpha x)^n\le C\int W\alpha^{n/2}\{P^n+y^n+(F/G)^n\}.
\end{equation}

\step{The weighted estimate.}
With \(v=u,\ \zeta=\chi e^{\Phi(h)/2}\), \eqref{joint} and Young's
inequality give
\(\int W y^n\le C\int W(P^n+(\alpha^2x)^n)\).
For \(\psi=W^{1/n}\) set \(\lambda=a/n>1\). Direct differentiation gives
\begin{equation}\label{diffweight}
 \frac{\mathcal L\psi}{\psi}
 =(1-\lambda)V+\lambda f/u-2\lambda(\lambda-1)y
 -2\alpha r/n+2(\alpha/n-\alpha'/n-\alpha^2/n^2)x-4\lambda \alpha\Gamma(\ell,h)/n .
\end{equation}
In \eqref{diffweight} absorb the last term into the negative \(y\) term and \(C \alpha^2x\). In
particular \(\mathcal L\psi\le C\psi(f/u+\alpha F/G+\alpha x)\). All three terms on the
right belong to \(L^n\) by the preliminary integrability estimates. By
\eqref{moment},
\(\int WV^n\le C\int W((f/u)^n+(\alpha F/G)^n+(\alpha x)^n)\).
Let \(X_1=\int W(\alpha x)^n,\ X_2=\int W(V^n+y^n)\). The two
estimates just proved and \eqref{small} have the form
\[
 X_2\le C(X_1+D),\qquad X_1\le C \alpha_0^{n/2}X_2+CD,\qquad
 D=\int W\{(f/u)^n+\alpha^{n/2}(F/G)^n\}.
\]
Choose \(\alpha_0\) with \(C^2\alpha_0^{n/2}<1/2\). Then \(X_2\le C'D\) independently
of the smaller slope \(\alpha_1\). Since \(a\ge n,\ u\le1\),
\begin{equation}\label{weighted}
 \int WV^n\le C\int e^{\Phi(h)}f^n+C\int W\alpha^{n/2}(F/G)^n .
\end{equation}

\subsubsection{The contradiction in higher dimensions}\label{exclusion}
Normalize \(v_1=1\) and take \(f=1\) on \(D_1\), supported in \(2D_1\). For
either source \(b\) and solution \(w=\mathcal L^{-1}b\),
\begin{equation}\label{testfunc}
 \int bw\ge\frac{(\int b\chi)^2}{\int(|\nabla\chi|^2+V\chi^2)}
\end{equation}
by Cauchy--Schwarz for the quadratic form of \(\mathcal L\).
Take \(\chi=(1-d_g(\gamma(1),\cdot)/c)_+\) in \eqref{testfunc}.
Volume doubling and the weak Harnack inequality in
Lemma~\ref{iteration} give
\(\inf_{D_1}u\ge c_0>0\). Take \(a\beta+(1-\alpha_0)\epsilon<(d-2)\alpha_0\) in
\eqref{prop}. Write \(z=z_i,\ r=r_i\) as in \eqref{ray}.
Iterate \eqref{prop} until the scale lies in \([r,Hr)\). By \eqref{ray}
a bounded chain of balls of radius \(cr\) then reaches \(z\). With
\(Q=B(z,cr)\),
\[
 \rho=|Q|/r^d\ge c_3 r^\epsilon,\qquad
 U=\inf_{2Q}u\ge c_3 r^\beta,\qquad \sup_{2Q}u\le C U.
\]
Take \(F=r^{-2}\) on \(Q\), supported in \(2Q\), between zero and
\(r^{-2}\). Then \(\int G\le C\rho r^{d-2}\) and \(\inf_{2Q}G\ge a_*>0\).
For the latter, \eqref{testfunc} with a distance cutoff on \(Q\) gives \(\int FG\ge c r^{-2}|Q|\) and
hence \(\av_{2Q}G\ge c\). Apply Lemma~\ref{iteration} to \(G+1\)
with \(P=|VG-F|/(2(G+1))\), since \(\Delta_g(G+1)=(VG-F)/2\).
The lower bound on the mean of \(G\) then gives
\(\sup_{2Q}G\le C\av_{2Q}G\). The weak Harnack inequality for
\(G\) now gives the claim.

In \eqref{logweight} normalize \(\Phi(\log a_*)=0,\ \alpha=\alpha_1\) above this level. Since \((cr)^2\av_Q
|R|\ge c_\delta>0\) by \eqref{same}, the left side of \eqref{weighted} is at
least \(c'_\delta\rho U^a\) by Jensen's inequality. The last term is at most \(C
\alpha_1^{n/2}\rho U^a\), since \(e^{\Phi}G^{-n}\le a_*^{-n}\) on \(2Q\). Choose
\(\alpha_1\) now to absorb it. As \(e^{\Phi}\le C_\Phi G^{\alpha_0}\), H\"older's inequality on
\(2D_1\) gives
\[
 c r^{a\beta+(1-\alpha_0)\epsilon}\le \rho^{1-\alpha_0}U^a\le C_\Phi r^{(d-2)\alpha_0},
\]
which contradicts \(r\to0\). Together with Section~\ref{four},
this rules out \eqref{ray}. The upper bound follows from
\eqref{radius} and H\"older's inequality. Thus
\begin{equation}\label{balanced}
        0<c_0\le (br_g(x))^2\av_{Q_x}|R|\le\eta\qquad(x\in X).
\end{equation}

\section{Pluricanonical sections and the auxiliary equation}\label{sec:construction}\runninghead{Sections and the auxiliary equation}

\subsection{Pluricanonical sections}\label{sections}
With \(r_g,Q_x\) as in \eqref{radius}, let \(\widehat d\) be the
length distance of \(\widehat g=r_g^{-2}g\) and set \(V_x=|Q_x|\).
Write \(K_X\) for the canonical bundle of \(X\), with its Hermitian
metric induced by \(g\). For a holomorphic section \(s\) of
\(K_X^j=K_X^{\otimes j}\) we use the power \(|s|_g^{2/j}\), which
is unchanged when \(s\) and \(j\) are replaced by \(s^m\) and \(mj\).

\begin{proposition}\label{sectionprop}
There exist \(c,C,\epsilon_0>0\) and \(0<\delta<1\) such that for
each \(x\in X\) there are an integer \(j\ge1\) and holomorphic
sections \(s,\sigma\) of \(K_X^j\) for which
\(p_x=|s|_g^{2/j}\) and \(q_x=|\sigma|_g^{2/j}\) satisfy
\begin{equation}\label{peaks}
 \begin{gathered}
 p_x(x)=q_x(x)=1,\qquad p_x(y)\le C e^{-c\widehat d(x,y)},\\
 \int_X\big(e^{\epsilon_0\widehat d(x,y)}q_x(y)+q_x(y)^{1-\delta}\big)
       \,dV(y)\le C V_x .
 \end{gathered}
\end{equation}
The degree \(j\) may depend on \(x\).
\end{proposition}
We use the first section to construct local projective coordinates
and the second to compare distances in Section~\ref{complete}.
We obtain both by minimizing the same integral for different exponents.

\subsubsection{Rescaling the curvature bound}\label{rescale}
For the proof of Proposition~\ref{sectionprop} we need the following
variant of \eqref{radius}. For \(M\ge1\) define \(r_M\) by using \(MK_p\)
in place of \(K_p\). Thus \(r_1=r_g\).
Let \(\widehat d_M\) be the length distance of \(r_M^{-2}g\),
\(Q_y^M=B_g(y,br_M(y))\) and \(V_y^M=|Q_y^M|\).
There are constants \(A,\theta>0\) such that
\begin{equation}\label{scaleM}
 cM^{-A}r_g\le r_M\le CM^{-\theta}r_g,\qquad
 c\le M(br_M(y))^2\av_{Q_y^M}|R|\le C .
\end{equation}
Indeed, for \(s\le br_g(y)\) the doubling property of the
measure \(|R|\,dV\) and \eqref{balanced} give \(K_1(y,s)\ge c(s/r_g(y))^N\) for
fixed \(N\). For a ball of radius \(s\) with center \(z\) and \(d_g(y,z)+s\le
br_g(y)\), relative volume and \eqref{same} give \(K_p(z,s)\le
C(s/r_g(y))^{2-d/p}\). These two inequalities give the two bounds for \(r_M(y)\). For large \(M\)
apply \eqref{same} on \(B_g(y,r_M(y))\) and use \eqref{volcmp}
on the minimizing ball in \eqref{radius} to obtain
\(\eta\le C M K_1(y,r_M(y))\). Doubling for \(|R|\,dV\) gives the
lower bound at radius \(br_M(y)\). The upper bound follows from
\(MK_p(y,br_M(y))\le\eta\). For bounded \(M\) use
\(r_M\asymp r_g\) and \eqref{balanced}.

Since \(r_M\) is 1-Lipschitz, \(|d\log r_M|\le ds_g/r_M\) along
curves. Integrating gives
\begin{equation}\label{properbackground}
 \widehat d_M(y,z)\ge\log(1+d_g(y,z)/r_M(y)).
\end{equation}
Thus closed \(\widehat d_M\)-balls are compact. For small \(t>0\)
the \(\widehat d_M\)-ball of radius \(t\) about \(y\) contains
\(B_g(y,tr_M(y)/2)\) and is contained in \(B_g(y,2tr_M(y))\).
A maximal separated net at a sufficiently small fixed
distance has bounded degree when neighbors at three times that distance are
joined, by disjointness and local doubling. A curve of length \(h\) passes
through a chain of at most \(C(1+h)\) neighbors, by subdivision. Neighbor
volumes are comparable. Counting chains gives
\begin{equation}\label{growth}
 V_y^M/V_z^M\le C e^{C \widehat d_M(y,z)},\qquad
 \int e^{-H \widehat d_M(y,z)}dV(z)\le C V_y^M
\end{equation}
for all sufficiently large fixed \(H\). Also \(\widehat d_M\ge cM^\theta \widehat d\) and
\(V_y^M\ge cM^{-dA}V_y\). On \(Q_y^M\), for any holomorphic section
\(s\) of \(K_X^j\),
\begin{equation}\label{submean}
 |s(y)|_g^{2M/j}V_y^M\le C\int_{Q_y^M}|s|_g^{2M/j}\,dV .
\end{equation}
Indeed,
\(\Delta_g(|s|_g^2+\epsilon)^{M/j}\ge-M|R|(|s|_g^2+\epsilon)^{M/j}\).
Apply
Lemma~\ref{iteration} with \(a=1\) and \(MK_p\le\eta\), then let
\(\epsilon\downarrow0\). This also works at any smaller radius.

\subsubsection{A multiplier estimate}
Fix \(x\) and put \(P=\exp(\pm\lambda\min(\widehat d_M(x,\cdot),N))\),
\(0<\lambda\le1\). We need a complex function \(\chi\) such that
\begin{equation}\label{mult}
 \av_{Q_y^M}\left(|\chi-P|^2+|\bar\partial\chi|^2_{(-M\Ric(g))^{-1}}\right)
                     \le C\lambda^2P(y)^2\qquad(y\in X).
\end{equation}
Here the subscript denotes the dual Hermitian metric on covectors.
The mean bound \eqref{scaleM} does not give a pointwise lower bound
for \(-M\Ric(g)\) in terms of \(r_M^{-2}g\). We therefore construct
\(\chi\) by minimizing a quadratic functional.

We first show that for each \(K>0\) there is a constant \(C_K\) such that
\begin{equation}\label{FP}
 K\int r_M^{-2}|Y|^2\le\int|\nabla Y|^2+C_K\int M|R| |Y|^2
\end{equation}
for compactly supported vector fields. On balls of radius \(\tau
r_M(y),\ 0<\tau\le b\), the weight \(M|R|\) has mean at least \(c_\tau
r_M(y)^{-2}\) and second moment bounded by a fixed multiple of the squared
mean by \eqref{same} and \eqref{scaleM}. If \(w\) is the weight
divided by its mean on a ball \(D\) of this radius and
\(E=D\cap\{w>1/2\}\), then
\[
 \tfrac12\le\av_D w{\bf1}_E
      \le(\av_D w^2)^{1/2}(|E|/|D|)^{1/2}.
\]
Compare the average of \(|Y|\) on \(E\) with its average on \(D\)
using the Poincar\'e and Kato inequalities. This bounds the mean of
\(r_M^{-2}|Y|^2\) by \(C\tau^2\) times the mean of \(|\nabla Y|^2\) plus
\(C_\tau\) times the mean of \(M|R|\,|Y|^2\). A net at spacing comparable to
\(\tau\) has overlap bounded independently of \(\tau\). Sum and choose
\(\tau\) small.

For \(\varepsilon,t>0\) let
\(A_\varepsilon=-M\Ric(g)+\varepsilon g\) and
\(f=P-\exp(\pm\lambda N)\). Minimize
\[
 t\|u-f\|_2^2+\int|\bar\partial u|_{A_\varepsilon^{-1}}^2
\]
in the maximal graph domain in \(L^2\). The graph is closed by
distributional testing on compact sets. For
\(Z=A_\varepsilon^{-1}\bar\partial u\) the Euler equation and \(dA_\varepsilon=0\)
give
\begin{equation}\label{EL}
 \operatorname{div} Z=t(u-f),\qquad
 (A_\varepsilon)_{i\bar j}\nabla_{\bar k} Z^i
       =(A_\varepsilon)_{i\bar k}\nabla_{\bar j}Z^i.
\end{equation}
Local elliptic regularity suffices for the following integrations, or one
may smooth the compactly supported Lipschitz datum locally and pass in the
form norm. In a unitary eigenframe with eigenvalues of \(A_\varepsilon\) denoted by \(\lambda_i\),
\(P_{ij}=\nabla_{\bar j} Z^i\) satisfies
\(\lambda_iP_{ij}=\lambda_jP_{ji}\). Hence \(\sum
P_{ij}\overline{P_{ji}}=\sum
(\lambda_i/\lambda_j)|P_{ij}|^2\ge\kappa\sum|P_{ij}|^2\).

For a compactly supported \((1,0)\)-vector field \(Y\), the
commutation formulas for the covariant derivatives give
\begin{equation}\label{vector}
 \begin{aligned}
 \int|\operatorname{div}Y|^2
 &=\int\sum_{i,j}\nabla_{\bar j}Y^i\overline{\nabla_{\bar i}Y^j}
       +\int\Ric(g)(Y,\bar Y),\\
 \int(|\nabla'Y|^2-|\nabla''Y|^2)&=\int\Ric(g)(Y,\bar Y).
 \end{aligned}
\end{equation}
Here \(\nabla'\) and \(\nabla''\) are the two type components of
the covariant derivative. To check the signs in \eqref{vector},
let \(\alpha=Y^\flat\) be the \((0,1)\)-form with coefficients
\(g_{i\bar j}Y^i\). The Bochner--Kodaira formula
\cite[Theorem~1.3.1]{MV} gives
\[
 \|\bar\partial^*\alpha\|^2+\|\bar\partial\alpha\|^2
   =\|\nabla''Y\|^2+\int\Ric(g)(Y,\bar Y).
\]
Here \(\bar\partial^*\alpha=-\operatorname{div}Y\), and the alternating part
contributes \(\int(\sum|P_{ij}|^2-\sum P_{ij}\overline{P_{ji}})\), with
\(P\) formed from \(Y\). The K\"ahler identity
\(\Delta_{\bar\partial}=\Delta_\partial\) identifies the same sum of norms
with \(\|\nabla'Y\|^2\). Apply \eqref{vector} to \(\zeta Z\). With
\(Q=\int\zeta^2|\operatorname{div}Z|^2,\ U=\int\zeta^2 A_\varepsilon(Z,\bar Z),\
 T=\int|\nabla\zeta|^2|Z|^2\),
absorb the cross terms using the bound for \(\sum P_{ij}\overline{P_{ji}}\). Then test the
first equation in \eqref{EL} with \(\zeta^2\operatorname{div}Z\). This gives
\[
 \int|\nabla(\zeta Z)|^2\le C(Q+U+T),\qquad
 Q+tU\le 2t\int\zeta^2|\partial f||Z|+CT .
\]
Take \(\zeta=e^{-H \widehat d_M(y,\cdot)}\) times an expanding \(g\)-cutoff. Writing
\(D_0=\int r_M^{-2}\zeta^2|Z|^2\), we have \(T\le C H^2D_0+o(1)\) since
\(\varepsilon\int|Z|^2<\infty\). Choose \(H\) by \eqref{growth}, then \(K\)
large in \eqref{FP}, then \(t\) large compared with \(C_K/\kappa\). Thus
\(D_0\le C K^{-1}(Q+tU)+o(1)\), absorbing \(CT\) in the second inequality.
Since \(|\partial f|\le C\lambda P/r_M\) almost everywhere, \eqref{growth} and
Cauchy--Schwarz bound \(Q+tU\) by \(C\lambda^2P(y)^2 V_y^M+o(1)\). This proves
\eqref{mult} for \(A_\varepsilon\) with \(\chi_\varepsilon=u+\exp(\pm\lambda N)\).
Let \(\varepsilon\downarrow0\). The minima are bounded by \(t\|f\|_2^2\) and
the integrands increase. Weak compactness in each fixed graph norm, lower
semicontinuity and then monotone convergence give a single limit satisfying
\eqref{mult} for all balls.

\subsubsection{Minimization and reduction of the exponent}\label{minsections}
Fix a point \(x\), an integer \(j\) and \(1<M\le j/4\). Write \(\alpha=M/j\), and let
\begin{equation}\label{minnorm}
 B_M=V_x^{-1}\inf_{|s(x)|_g=1}\int|s|_g^{2\alpha}\,dV .
\end{equation}
The infimum is taken over holomorphic sections of \(K_X^j\).
If \(B_M<\infty\), it is attained by a section \(\sigma\), by the local
mean value inequality for powers of holomorphic functions, Montel's
theorem and Fatou's lemma. Normalize
\(d\mu=|\sigma|_g^{2\alpha}dV/(B_M V_x)\). By \eqref{submean} and a covering
of bounded overlap, integrating the error in \eqref{mult} against \(\mu\)
gives at most \(C\lambda^2\int P^2\,d\mu\). Indeed, the density at every
point of a covering ball is at most \(C\) times its average on a fixed
enlargement, where \(P\) is comparable.

Apply the \(L^2\) estimate for \(\bar\partial\) on complete
K\"ahler manifolds \cite[Theorem~5.1]{D} (see also \cite[Section~1.3]{MV})
to \(\bar\partial(\chi\sigma)\) as a top form with values in \(K_X^{j-1}\),
with local weight
\[
 (M-1)\log\det g+(1-\alpha)\log|\sigma_{\rm loc}|^2 .
\]
Its curvature is bounded below by \(-(M-1)\Ric(g)\). For regularization replace the
logarithm's argument by \(|\sigma_{\rm loc}|^2+\epsilon(\det g)^j\). The
logarithm of this sum is plurisubharmonic and the regularized weighted data norm is no
larger. Local compactness of the holomorphic remainders and Fatou's lemma give a
holomorphic \(\tau\) with
\[
 \|z-P\|_{2,\mu}\le C\lambda\sqrt{M/(M-1)}\|P\|_{2,\mu},\qquad z=\tau/\sigma.
\]
Choose \(\lambda=c_0\sqrt{(M-1)/M}\) to make the coefficient at most \(1/20\).

Write \(\mathbb E\) for expectation with respect to \(\mu\). The quotient \(z\) is
defined almost everywhere and belongs to \(L^2(\mu)\), hence the trial
sections below have finite \(2\alpha\)-moment. For any such quotient the
first variation in \(\sigma+r(\tau-z(x)\sigma)\) gives \(\mathbb E z=z(x)\),
using both real and imaginary directions. Indeed, apply concavity of
\(s^\alpha\) at one for both signs of \(r\). With \(z_0=z-\mathbb Ez\), the
symmetric second variation gives
\[
 (1-2\alpha)\|\Re z_0\|_2^2\le\|\Im z_0\|_2^2 .
\]
Differentiation is justified because the symmetric difference of
\(|1+w|^{2\alpha}\) at zero is bounded by \(C|w|^2\), by Taylor on
\(|w|<1/2\) and direct estimation elsewhere. As \(P\) is real, \(\|P-\mathbb
E P\|_2\le(1+\sqrt2)\|P-z\|_2\le\|P\|_2/5\). Hence \(\operatorname{Var}
P\le(\mathbb E P)^2/24\). The two functions \(P_+,P_-\) obtained by choosing opposite signs in \(P\) are
reciprocal, so Cauchy--Schwarz applied to their covariance gives \(\mathbb E
P_+\mathbb E P_-\le24/23\). By \eqref{submean}, \(\mathbb E P_-\ge c
M^{-dA}/B_M\). Let \(N\to\infty\) and use \eqref{scaleM}. For
\(w=|\sigma|_g^{2M/j}\) we have proved
\begin{equation}\label{dec}
 \int e^{a_M \widehat d(x,y)}w(y)\,dV(y)\le C M^{dA} B_M^2 V_x,\qquad
 a_M=c M^\theta\sqrt{(M-1)/M}.
\end{equation}

\step{Sections with prescribed first jets.}
In a holomorphic frame \(e\) of \(K_X\) near \(x\), remove the constant, linear and
pure quadratic terms of its weight by a holomorphic change of frame.
Since \(-\Ric(g)>0\), this gives \(|e|_g^2\le e^{-c_x|z|^2}\) and \(|e(x)|_g=1\).
Cut off \(e^m\) and \(z_i e^m\) in this chart. Use \cite[Theorem~5.1]{D}
to solve the corresponding \(\bar\partial\)-equations with the
additional weight \((n+1)\chi\log(|z|^2+\epsilon)\),
where \(\chi=1\) near zero and vanishes before the cutoff annulus. Its
negative Levi part is bounded on a fixed compact set and absorbed by
\(-(m-1)\Ric(g)\) for \(m\) large. The data on the outer annulus are exponentially
small in \(m\). The limiting corrections have zero first jet since
\(|z|^{-2n-2}\) is not integrable against the squared modulus of a nonzero
constant or linear leading term. Thus there are global holomorphic
\(L^2\) sections \(s_0,\ldots,s_n\) of \(K_X^m\) with
\begin{equation}\label{jets}
 s_0=(1+O(|z|^2))e^m,\qquad s_i=(z_i+O(|z|^2))e^m\quad(1\le i\le n).
\end{equation}
Gaussian integration gives \(\|s_0\|_2^2=O_x(m^{-n})\).

Fix \(H\) as in \eqref{growth}, and choose a large integer \(M_*\).
Take \(m=2^kM_*\) large enough that \(\|s_0\|_2^2\le V_x\).
For \(j=4m\) the section \(s_0^4\) gives \(B_m\le1\) in \eqref{minnorm},
since \(|s_0^4|_g^{2m/j}=|s_0|_g^2\). Keep \(j\) fixed and abbreviate
\(\widehat d(x,\cdot)\) to \(\widehat d\). For \(M\ge M_*\)
let \(t=H/a_M\le1/2\). H\"older's inequality applied to \eqref{dec} and the unweighted
mass gives
\(\int e^{H\widehat d}w\le(C M^{dA}B_M)^t B_M V_x\).
By Cauchy--Schwarz with the weight \(e^{-H\widehat d}\),
\[
 \log^+ B_{M/2}\le \tfrac34\log^+B_M+C,
\]
since \(t\log M\) is bounded. Iteration yields \(B_{M_*}\le C\). Taking
\(M_*\) sufficiently large, \eqref{dec}, \eqref{submean} and \eqref{growth}
give \(w(y)\le C\exp(-(a_{M_*}-C)\widehat d(x,y))\), which proves the first assertion
in \eqref{peaks} after taking the \(M_*\)-th root.

For \(M'<M\), \(H(M-M')\le a_M M'\) implies
\(w^{M'/M}\le e^{a_M \widehat d}w+e^{-H\widehat d}\) by the weighted arithmetic and geometric
means. Choose \(0<\delta<1/2\) with
\(2H\delta\le(1-\delta)\min_{[1+\delta,M_*]}a_M\), possible because the
minimum has order at least \(\sqrt\delta\). Decrease the exponent in finitely many steps
of length at most \(\delta\) to \(1+\delta\), minimizing anew at each step.
Write \(q_x\) for the power \(|\sigma|_g^{2/j}\) of the norm of the last minimizer. The
step to \(1-\delta\) gives the required smaller power. H\"older's inequality applied to
\(e^{a_{1+\delta}\widehat d}q_x^{1+\delta}\) and \(e^{-H\widehat d}\) gives \(\int
e^{\epsilon_0 \widehat d}q_x\le C V_x\) with
\(\epsilon_0=(a_{1+\delta}-H\delta)/(1+\delta)>0\). This proves
\eqref{peaks}. \hfill\qedsymbol

\subsubsection{A smooth exhaustion and local projective coordinates}\label{exhaustion}
Fix \(o\in X\).
Cover \(X\) by closed \(\widehat d\)-balls \(K_i\) of fixed radius
centered at a separated net \(\{x_i\}\). By compactness and
\eqref{peaks}, finitely many sections \(s_l\) of degrees \(j_l\)
satisfy \(\max_l|s_l|_g^{2/j_l}>e^{-1}\) on \(K_i\).
Take a common multiple \(J_i\) of their degrees at least the logarithm of
their number. Then
\[
 U_i=J_i^{-1}\log\sum_l |s_l|_g^{2J_i/j_l}\ge-1\ \text{on }K_i,\quad
 U_i\le C-c\widehat d(x_i,\cdot),\qquad \ddc U_i\ge\Ric(g)
\]
off the common zeros. Choose a smooth nondecreasing function \(\beta\)
equal to zero on \((-\infty,-2]\) and to one on \([-1,\infty)\).
Set \(\xi_i=\beta(U_i)\) and \(v_i=\int_{-2}^{U_i}\beta(t)\,dt\).
Both extend smoothly by zero and have
supports in balls of fixed radius \(R_0\) with overlap at most \(N_0\),
by the net construction preceding \eqref{growth}. Indeed,
\[
 \ddc v_i=\beta(U_i)\ddc U_i+\beta'(U_i)\,dU_i\wedge d^cU_i
 \ge\Ric(g)+c\,d\xi_i\wedge d^c\xi_i
\]
since
\((\beta')^2\le\|\beta'\|_\infty\beta'\). Set
\[
 P_*=C-(2N_0)^{-1}\sum_i v_i\ge0,\quad P_0=(1-e^{-P_*})/2,\qquad
 T=1+R_0+\frac{\sum_i\widehat d(o,x_i)\xi_i}{\sum_i\xi_i}.
\]
The denominator is at least one and the distances \(\widehat d(o,x_i)\) for which \(\xi_i\ne0\) differ by at most
\(2R_0\). Differentiating and applying Cauchy--Schwarz gives
\begin{equation}\label{height}
  \begin{gathered}
 1+\widehat d(o,\cdot)\le T\le 1+\widehat d(o,\cdot)+2R_0,\\
 A_0=-\Ric(g)-\ddc P_0\ge-\tfrac12\Ric(g),\qquad
 dP_0\wedge d^cP_0+dT\wedge d^cT\le C A_0 .
 \end{gathered}
\end{equation}
Indeed,
\(-\Ric(g)-\ddc P_*\ge-\tfrac12\Ric(g)+c'\sum_i d\xi_i\wedge d^c\xi_i\),
and differentiation of the exponential gives an additional positive
multiple of \(dP_*\wedge d^cP_*\).

At any fixed point take the \(n+1\) sections in \eqref{jets}. Their
squared norms are at most \(C_x/V_y\le C_x e^{CT(y)}\) by \eqref{submean}
with \(M=1\) and Jensen's inequality, with constants allowed to
depend on the degree. Multiply all by a common sufficiently high power of
the section giving \(p_x\) in \eqref{peaks}. In taking this power use \(\widehat d(x,y)\ge
T(y)-1-2R_0-\widehat d(o,x)\). The resulting sections \(s_0,\ldots,s_n\) of a common
degree \(m\) have \(|s_i|_g^2\le C_s e^{-D_0 T}\) for any prescribed
\(D_0\), and their ratios give local coordinates. The Jacobian
\begin{equation}\label{jacobian}
 \Xi=s_0^{n+1}\,d(s_1/s_0)\wedge\cdots\wedge d(s_n/s_0)
\end{equation}
extends holomorphically to a section of \(K_X^j\), \(j=(n+1)m+1\).
Indeed, its local coefficient is the determinant whose first row
consists of the coefficients of the \(s_i\) and whose remaining rows
consist of their first derivatives. The open sets \(U=\{\Xi\ne0\}\)
obtained in this way cover \(X\).

\subsection{The auxiliary Monge--Amp\`ere equation}\label{auxiliary}
Fix \(U=\{\Xi\ne0\}\) as in \eqref{jacobian}. We shall construct a
smooth solution of \eqref{MA} on \(U\) for each \(N\), with the
bounds \eqref{limitaux} and \eqref{expenergy}. Increasing the slope
of the exponent when the volume density is small gives integrability
near the divisor \(\{\Xi=0\}\). An upper bound on the slope gives a
uniform lower bound on the Ricci curvature.

Choose a smooth convex function \(\psi\) with \(\psi=0\) on
\((-\infty,0]\), \(\psi'=1\) on \([1,\infty)\) and \(0\le\psi'\le1\).
For \(A>1\) set
\begin{equation}\label{slopes}
 G_N(t)=t+(A-1)\psi(t-N),\quad F_N(u)=-G_N(-u),\qquad N=1,2,\ldots .
\end{equation}
We choose \(A\) below, independently of \(N\) on each \(U\).
Consider the equation
\begin{equation}\label{MA}
        k=-\Ric(g)+\ddc u>0,\qquad k^n=e^{F_N(u)}g^n .
\end{equation}
Since \(1\le F_N'\le A\) and \(F_N''\le0\),
\begin{equation}\label{auxric}
 \Ric(k)=-F_N'(u)k+(1-F_N'(u))\Ric(g)
             -F_N''(u)\,du\wedge d^cu\ge-Ak .
\end{equation}
Until we pass to the limit in Section~\ref{limit}, \(k\) denotes
an auxiliary metric. We use \(\Delta_k=\tr_k\ddc\) and
\(\Gamma_k(f)=|\partial f|_k^2\) as for \(g\).

\subsubsection{Estimates near the zero set of the Jacobian}
Set \(r(x)=b\min(1,r_g(x))\). Equations \eqref{properbackground}, \eqref{growth} and \eqref{height} imply
\begin{equation}\label{Tvolume}
 |\log r|+|\log V_x|\le C T,\quad |\{T<h\}|_g\le Ce^{Ch}.
\end{equation}
The oscillation of \(T\) on \(B_g(x,10r(x))\) is uniformly bounded.
To estimate the volume near \(\{\Xi=0\}\), we first bound the
derivative of a section in terms of the \(L^p\) norm of \(R\),
without differentiating \(R\) in the final estimate.
For a holomorphic section \(s\) of \(K_X^l\) put
\(J_0=|\nabla^g s|_g^2\), where \(\nabla^g\) is the Chern connection.
We claim that, for \(r=r(x)\),
\begin{equation}\label{jet}
 r^{2p}\av_{B_g(x,2r)}J_0^p\le C_l\sup_{B_g(x,5r)}|s|_g^{2p}.
\end{equation}
We may assume \(s\not\equiv0\). Normalize \(\sup_{B_g(x,5r)}|s|_g^2=1\), rescale the ball
of radius \(r\) to radius one and write \(f=|s|_g^2\),
\(J=|\nabla^g s|_g^2\) in the rescaled metric. Then
\[
 \Delta_g f=J-l|R|f,\qquad \Gamma(f)=fJ,\qquad \ddc f-lf\Ric(g)\ge0
\]
and the last form has rank at most one and trace \(J\), by differentiation
in a local frame. Applying the Bochner formula to \(f\) gives
\[
 \begin{aligned}
  2\Gamma_2(f)+|R|\Gamma(f)&\ge|\ddc f|^2\ge J^2-2lf|R|J,\\
  2\Gamma_2(f)&=f\Delta_g J+J^2+l|R|fJ+2lf\Gamma(|R|,f),
 \end{aligned}
\]
where \(\Gamma_2\) is defined in \eqref{gamma2}.
It follows that
\(\Delta_g J\ge-(3l+1)|R|J-2l\Gamma(|R|,f)\), also at the zeros by continuity.

For a cutoff \(\eta\) equal to one on \(B_2\) and supported in \(B_4\), set
\(E=\eta^2,\ X=1+EJ,\ Y=|\eta|^3|\partial J|/\sqrt X\). Write \(\mathcal
D(a,b)=a\Delta_g b+\Gamma(a,b)=\tfrac12\operatorname{div}(a\nabla b)\).
By the divergence theorem, both functions
\[
 D_1=\mathcal D(EX^{p-1},f),\qquad
 D_2=\mathcal D(E^2X^{p-2},J)+2l\mathcal D(|R|E^2X^{p-2},f)
\]
have integral zero.
In \(D_2\) the term \(-2lE^2X^{p-2}\Gamma(|R|,f)\) from \(\Delta_g J\) cancels against
the derivative of \(|R|\) in the second divergence. The differentiated power
of \(X\) contributes the positive term \((p-2)E^3X^{p-3}|\partial J|^2\).
Using \(|\eta\partial f|\le\sqrt X\), \(|\partial E|\le C|\eta|\), expansion
gives
\begin{align*}
 X^{2-p}D_1&\ge X^2-C_l\{(1+|R|)X+X^{3/2}+YX\},\\
 X^{2-p}D_2&\ge(p-2)Y^2-C_l\{Y\sqrt X+|R|X+|R|\sqrt X+|R|Y+|R|^2\}.
\end{align*}
Since \(p>2\), add a sufficiently large fixed multiple of the second
inequality to the first and absorb the \(Y\)-terms by completing the square.
Young's inequality and integration give \(\int_{B_2}X^p\le C_l\int_{B_5}(1+|R|)^p\),
which proves \eqref{jet} by \eqref{Kp} and \eqref{radius}.

For the sections in \eqref{jacobian}, put
\[
 F=\sum_{i=0}^n|s_i|_g^2,\qquad
 \Lambda=\sum_{i=0}^n\big(\ddc |s_i|_g^2-m|s_i|_g^2\Ric(g)\big).
\]
Each summand of \(\Lambda\) is semipositive of rank at most one.
Subtracting multiples of the first row in the determinant replaces
ordinary derivatives by covariant derivatives. Expansion and the
Cauchy--Binet formula give
\[
 |\Xi|_g^2\le(n+1)F\det_g\Lambda\le C F\Big(\sum|\nabla^gs_i|^2\Big)^n .
\]
Thus \eqref{jet}, H\"older's inequality and \eqref{submean} applied at a smaller radius give
\[
 |\Xi|_g^2\le C_s r^{-2n}e^{-(n+1)D_0 T}\le C_s e^{-T}
\]
if the prescribed \(D_0\) was sufficiently large. Set
\begin{equation}\label{exhP}
 \rho=-j^{-1}\log|\Xi|_g^2+C_s\ge1+T/j,\quad
 P=\rho+\varepsilon F,\quad \alpha=-\Ric(g)+\varepsilon \ddc F .
\end{equation}
For small fixed \(\varepsilon\), \(0\le\varepsilon F\le1,\ \ddc P=\alpha\ge
-\tfrac12\Ric(g)+\varepsilon\Lambda\) on \(U\), and \(\alpha^n\ge e^{-C_s-jP}g^n\). Both
\(P,\rho\) are proper on \(U\), and \(\alpha\) is smooth on \(X\).

For \(n(1+\delta)<p,\ 0<\delta<1\), put \(H=\tr_g\alpha\). We have
\begin{equation}\label{shell}
 \int_{l<P<l+1}(\Gamma_g P)^{1+\delta}H^{(n-1)(1+\delta)}dV\le C_s e^{C_1 j l}\qquad(l\ge1).
\end{equation}
Indeed, \(H\le |R|+\tr_g\Lambda\) and \(\Gamma_gP\le
C_s(\tr_g\Lambda+|\Xi|_g^{-2}|\nabla^g\Xi|^2)\). On this layer \(T\le
jl,\ |\Xi|_g^{-2}\le e^{2jl}\). Cover \(\{T\le jl\}\) by \(2r\)-balls with
pairwise disjoint concentric balls of one tenth the radius, using the Lipschitz control of \(r\). Their volumes
sum to at most \(Ce^{Cjl}\) by doubling and bounded oscillation. Apply
\eqref{jet} to all sections including \(\Xi\), absorbing
\(r^{-2n(1+\delta)}\) by \eqref{Tvolume}. The exponent \(C_1\) is
independent of the sections.

\subsubsection{Boundary and interior barriers}
Take \(A>2j+2\). We shall impose one further lower bound on \(A\)
in Section~\ref{energy}. For each large regular value \(l\) of \(P\),
let \(\Omega_l=\{P<l\}\). We solve \eqref{MA} there for
\(v=u-\varepsilon F\) with boundary value \(b_l=1+\sqrt l\).
Two lower barriers for \(v\) are
\begin{equation}\label{subsol}
 -P/2-C_N,\qquad b_l+L_l(P-l),\qquad L_l=\exp(C_s+3+(j+1)l).
\end{equation}
The corresponding forms are \(\alpha/2,(1+L_l)\alpha\). The first inequality
follows from the linear part of slope \(A\) at negative infinity and
\(\alpha^n/g^n\ge e^{-C_s-jP}\). The second follows from \(F_N(u)\le u\le
b_l+1\) for that barrier. The latter has the prescribed boundary values.
Since \(F_N\) is increasing, we can apply the Dirichlet existence
theorem \cite[Theorem~1.1]{GL} to \(2v\). The factor of two accounts for
Guan and Li's convention \(\tfrac i2\partial\bar\partial\).
Comparison bounds the solution from below by both functions in \eqref{subsol}.

Take \(v_0=u-\tau\rho,\ 0\le\tau\le1\). On \(v_0>0\), \(F_N(u)=u\), so
\(\Delta_g v_0\ge n e^{v_0/n}-2|R|\). Consequently \(h=e^{\psi(v_0)}\) satisfies
\eqref{absorb} with \(P_1=2|R|+ne\). For \(\tau=2/\sqrt l\) and large \(l\),
\(v_0<0\) on the boundary. Extend \(h\) by one across it. Applying
\eqref{absorb} at scale \(r(x)\) gives
\begin{equation}\label{bar}
                -P/2-C_N\le u\le C(1+T)+2\rho/\sqrt l .
\end{equation}
The upper bound is independent of \(N\). Increasing \(C_N\) if
necessary, we obtain
\begin{equation}\label{Vdef}
 V=P+v+C_N+1=\rho+u+C_N+1,\qquad
 \ddc V=k,\qquad V\ge1+P/2.
\end{equation}
The maximum \(V_b\) of \(V\) is attained on the boundary.
There \(dv=p_l\,dP,\ p_l\le L_l\) by the second barrier in \eqref{subsol}. Differentiating
tangentially gives \(k_T=(1+p_l)\alpha_T\) on the complex tangent space,
hence \(1+p_l>0\) since \(n\ge2\).

\subsubsection{A boundary estimate and passage to the limit}
Let \(G=\Gamma_k V,\ Z=(G\exp(-MV+e^{-V}))^\delta\) with \(\delta\) from
\eqref{shell}. In a \(k\)-unitary frame set \(X=\partial V,\ Y=\partial
G,\ H_2=\nabla^{2,0}V\). Then \(Y=H_2\bar X+X,\ \Delta_k G\ge n-AG+|H_2|^2\).
Here we used \eqref{Vdef} and \eqref{auxric}. Substitute \(|H_2|^2\ge |Y-X|^2/G\) in \(\Delta_k\log G\). Completing the square
in \(\partial\log Z\) gives on \(G>0\)
\[
 \frac{\Delta_k Z}{\delta Z}\ge e^{-V}G-A-(n+2)(M+1)-1/(\delta G).
\]
For \(M\ge1\) the right side is at least \(1/\delta\) when \(Z>K\) with
\(K\) sufficiently large. Thus \(f=\psi(Z-K)\) is smooth and satisfies \(\Delta_k f\ge f\).
Solve \(\Delta_k E=E,\ E|_{\partial\Omega_l}=f\). Comparison gives
\begin{equation}\label{rough}
            0\le f\le E,\qquad G\le C e^{MV}(1+E)^{1/\delta}.
\end{equation}
Use Green's formula with \(w=V_b-V+l-P\ge0\). It vanishes on the boundary
and \(-\Delta_k w=n+\tr_k\alpha\). With \(D_1=|\partial P|_g\), up to the fixed
volume normalization,
\[
 \int E(n+\tr_k\alpha)k^n
 \le C\int_{P=l} f(2+p_l)e^u\Gamma_kP\,D_1^{-1} dA_g .
\]
In a frame normal to the level, the cofactor identity gives
\(e^u\Gamma_kP=D_1^2\det_{g_T}k_T\le D_1^2(1+p_l)^{n-1}H^{n-1}\).
Since \(G=(1+p_l)^2\Gamma_kP\), \(u\ge0\) there and \(1+p_l\le C_s
e^{2jl}\), the integrand is at most
\(C_s e^{(C_2j-\delta M)l}D_1^{1+2\delta}H^{(n-1)(1+\delta)}\).
Coarea and \eqref{shell} allow us to choose a regular value \(l_i\) in each large unit interval
with surface integral of the last two factors bounded by \(C_s e^{C_1jl}\).
Fix \(M=C_3j\) with \(\delta C_3>C_1+C_2+1\). Writing \(u_i,k_i,V_i,G_i,E_i\) for the corresponding functions
and metrics on \(\Omega_{l_i}\), we have
\begin{equation}\label{flux}
                  \int E_i(n+\tr_{k_i}\alpha)k_i^n\longrightarrow0 .
\end{equation}

\step{Local convergence.}
Fix \(N\) for this limit. On every compact subset of \(U\), \eqref{bar}
bounds \(u_i,V_i\) and bounds the density from above and below. On
\(\{V_i<L\}\subset\{P<2L\}\), set \(H_i=\tr_{k_i}g\). The Chern--Lu inequality
\cite[Proposition~7.2]{Rubinstein} gives \(\Delta_{k_i} \log H_i\ge-A-C_L H_i\),
while \(\Delta_{k_i} (-u_i)=-\tr_{k_i}\Ric(g)-n\ge c_LH_i-n\). Maximize
\((L-V_i)^2 H_i e^{-\tau u_i-E_i}\) with \(\tau c_L>C_L+1\). At the maximum,
with \(d_0=L-V_i\),
\[
 d_0^2 H_i\le (A+\tau n+E_i)d_0^2+2nd_0+2G_i .
\]
By \eqref{rough}, multiplying the right side by \(e^{-E_i}\) gives a uniform bound.
Choosing \(L\) above the bound for \(V_i\) on a given compact set yields
uniform ellipticity there wherever \(E_i\le2\), using the determinant bound.

Set \(\chi_i=\chi(E_i)\), where \(\chi\) is a smooth cutoff equal to
one on \([0,1]\) and zero on \([2,\infty)\). For a compact
\(K\subset\{P\le s\}\), test
\(\Delta_{k_i} (1-e^{-E_i})=e^{-E_i}(E_i-\Gamma_{k_i}E_i)\) with \(\psi(s+2-P)\),
whose Laplacian is at least \(-\tr_{k_i}\alpha\). Equation \eqref{flux}
implies
\begin{equation}\label{cutenergy}
 \int_K e^{-E_i}\Gamma_{k_i}E_i\, k_i^n\to0,\qquad
 \chi_i\to1\ \text{in }W^{1,2}_{\rm loc}(U,g).
\end{equation}
In a chart write \(p_i=\log\det g+u_i,\ \ddc p_i=k_i\). Local boundedness and
subharmonicity bound the gradients in \(L^2_{\rm loc}\) by testing the
Laplacian of \((C+p_i)^2\). Extract a subsequence converging in \(L^2_{\rm
loc}\) and almost everywhere to \(p\), also taking \(E_i\to0\) almost
everywhere. All coefficients of \(\chi_i k_i^a\) are locally bounded for
\(0\le a\le n\). In distributions,
\[
 \chi_i k_i^a=\ddc (\chi_i p_i k_i^{a-1})+o(1)\qquad(1\le a\le n).
\]
Indeed, after one integration in each direction the errors pair a derivative
of \(\chi_i\) with either \(p_i\) times a test derivative or \(\partial
p_i\) times a test, with bounded cofactors on \(\supp d\chi_i\). They vanish
by Cauchy--Schwarz and \eqref{cutenergy}. At \(a=1\) the limit \(\ddc p\) has locally bounded coefficients, so
the real Laplacian is bounded and \(p\in C^{1,\beta}_{\rm loc}\) for every
\(\beta<1\). Induction using strong convergence of \(p_i\) and weak-*
convergence of the bounded coefficients identifies all the limits with
\((\ddc p)^a\) by Bedford--Taylor continuity \cite[Proposition~2.3]{BT}. At \(a=n\), \eqref{MA} passes by
dominated convergence. The interior estimate \cite[Theorem~1.2]{LLZ} applies
with right side locally positive and \(C^{1/2}\) and \(\beta>1-1/(5n-2)\).
The required plurisubharmonic solution is obtained by local convolution of
\(p\) and \cite[Proposition~2.3]{BT}, which also identifies its determinant
with the determinant of its bounded coefficient matrix almost everywhere.
The estimate gives \(C^{2,1/2}\), then positivity and elliptic bootstrapping
give smoothness. The local representatives agree by continuity.

A dual formula gives the remaining gradient bounds without
differentiating an inverse matrix. If \(w_i\rightharpoonup w\) in
\(W^{1,2}_{\rm loc}\) and \(a_i\ge0\) are locally uniformly bounded with
\(a_i\to a\) almost everywhere, then for any relatively compact subdomain
\(D_0\)
\begin{equation}\label{dual}
 \int_{D_0}a\Gamma_k w\,dV\le\liminf_i
                   \int_{D_0}a_i\chi_i\Gamma_{k_i}w_i\,dV .
\end{equation}
Indeed, \(\Gamma_k w=\sup_Z(2\Re\partial w(Z)-k(Z,\bar Z))\). Insert a fixed
smooth compactly supported vector field on the right of \eqref{dual} before
passing to the limit. The gradient term converges weakly against a strongly
converging test, and \(\chi_i k_i\) converges weak-* against \(L^1\)
tests. Taking the supremum after integration gives the claim by
approximation of the maximizing field in \(L^2\). Writing a fixed
semipositive form locally as a sum of squares of covectors and applying
the same dual formula to each term gives lower semicontinuity of its
trace. In particular, take \(w_i=V_i\), \(a_i=1\) and use
\eqref{rough}. Where \(\chi_i>0\) we have \(E_i\le2\), so dominated
convergence on the upper bound and localization give
\begin{equation}\label{limitaux}
 -P/2-C_N\le u\le C(1+T),\qquad \ddc V=k,\qquad
 V\ge1+P/2,\qquad \Gamma_k V\le C_N e^{C_3 j V}.
\end{equation}
The last exponent is independent of \(N\).

\subsubsection{A weighted energy estimate}\label{energy}
Let \(W=-u,\ Y=W-P_0,\ H_0=\tr_k A_0,\ d\mu=k^n\). We have \(\Delta_k Y=H_0-n\)
and \(\Gamma_k T+\Gamma_k P_0\le C H_0\) by \eqref{height}. Choose
\(\lambda>0\) small and \(\gamma\ge1\) so \(\gamma\lambda\) exceeds the
volume growth exponent in \eqref{Tvolume} and \(C\gamma\lambda^2\le1/2\). We require
\(A>\gamma+1\) and \(A>2j+2\). Then
\begin{equation}\label{expenergy}
 \int_U e^{\gamma(Y-\lambda T)}
             (1+H_0+\Gamma_kY)\,d\mu\le C_N .
\end{equation}
On each domain \(\Omega_l\) we test the equation for \(Y\) with \(\Phi=e^{\gamma(Y-\lambda
T)}\theta(Y-a)\), where \(\theta\) is smooth, nondecreasing, zero on
\((-\infty,0]\) and one on \([1,\infty)\).
For fixed \(a\) this vanishes near the boundary for large levels since
\(W\le-b_l\) there. The derivative is bounded below in pairing with \(dY\)
by \(\Phi(\gamma\Gamma_kY/2-H_0/4)\). Thus
\(\int\Phi(3H_0/4+\gamma\Gamma_kY/2)\,d\mu\le n\int\Phi\,d\mu\). The right
side is bounded independently of \(a\) since \(\gamma
Y-G_N(W)\le(A-1)(N+1)\). Apply \eqref{dual} and its trace version on compact
subdomains with weights \(\Phi\,e^{F_N(u_i)}\), using the corresponding
\(Y_i\) in \(\Phi\). Exhaust \(U\) by these subdomains and let \(a\to-\infty\). This proves
\eqref{expenergy}.

\section{Comparison, convergence and completeness}\label{sec:limit}\runninghead{Convergence and completeness}

\subsection{Comparison near the divisor}\label{comparison}
Fix \(N\) and \(U=\{\Xi\ne0\}\) as in \eqref{jacobian}. The
metric \(k\) solving \eqref{MA} on \(U\) may be incomplete. To obtain
estimates up to the divisor, we first prove a comparison principle.
For \(b\ge1\) let \(R_b=(b-\Delta_k)^{-1}\) be the resolvent associated
with the closure of the form \(\int_U\Gamma_k(f)\,d\mu\) on
\(C_c^\infty(U)\), where \(d\mu=k^n\). In this subsection \(b\) is a
resolvent parameter and \(\Gamma=\Gamma_k\). We keep the notation
\(W=-u\), \(Y=W-P_0\) and \(H_0=\tr_k A_0\) of Section~\ref{energy}.

\subsubsection{A comparison principle under a growth assumption}\label{boundedcomp}
For \(0\le h\in C_c^\infty(U)\), \(v=R_bh\) is smooth and \(0\le
v\le\|h\|_\infty/b\). We shall use the implication
\begin{equation}\label{bounded}
 (b-\Delta_k)w\le0,\quad \sup_U w<\infty
       \quad\Longrightarrow\quad w\le0 .
\end{equation}
Indeed, subtract \(\epsilon(V+n)\), use \(\Delta_k V=n\) and
properness of \(V\) in \eqref{limitaux}, and let \(\epsilon\downarrow0\).
Thus if \((b-\Delta_k)B_1\ge F\ge0\) with \(B_1\ge0\), comparison with
the inverse of compact truncations of \(F\) and duality give \(\int
vF\le\int hB_1\). Take \(B_1=C(V+n)-Y+n\). By \eqref{limitaux}, \(T+|W|\le
C_N V\), and \(\Delta_k Y=H_0-n\). Taking \(C\) large yields
\begin{equation}\label{mass}
 \int v(V+H_0)\,d\mu<\infty,\qquad b\int v\,d\mu=\int h\,d\mu .
\end{equation}
For the equality compare \(bR_b\chi(V/i)\) with \(1-(V+n)/i\) and one, where
\(\chi\) is nonincreasing, one below one and zero above two. Since \(\int
e^{-CT}d\mu<\infty\) for some \(C\), \(|v\log v|\le C'(v+Tv+e^{-CT})\) is
integrable. Test with \(\log(1+v/\epsilon)\), cancel the constant by the
identity in \eqref{mass}, and let \(\epsilon\downarrow0\). This gives
\begin{equation}\label{entropy}
 \int_U\frac{\Gamma(v)}{v}\,d\mu<\infty\qquad(h\not\equiv0).
\end{equation}

\begin{lemma}\label{growthcompare}
Suppose \(0\le Z\le C(1+T+W_+)\) and \(\Delta_k Z\ge bZ-F\) distributionally on
\(U\), with \(F\ge0\) locally bounded. Then for every
\(0\le h\in C_c^\infty(U)\),
\[
                       \int hZ\,d\mu\le\int (R_b h)F\,d\mu.
\]
In particular \(F=0\) forces \(Z=0\), pointwise for the canonical upper
semicontinuous subsolution representative.
\end{lemma}
\begin{proof}
Assume \(h\not\equiv0\) and put \(v=R_bh\). We first construct
compactly supported cutoffs \(\xi_i\to1\) with
\begin{equation}\label{cut}
                  \int v(1+Z)^2\Gamma(\xi_i)\,d\mu\to0 .
\end{equation}
For \(\chi(T/\ell)\), split at \(Y-\lambda T=T\). Below this level the error is
dominated by \(CvH_0\), and above it by \(Ce^{\gamma(Y-\lambda T)}H_0\),
integrable by \eqref{mass} and \eqref{expenergy}, respectively. For the second cutoff observe that if
\(w\ge0,\ \Gamma(w)\le wF_0\) and \(w,F_0\) are integrable, then
\begin{equation}\label{hardy}
                \int w\,\Gamma(\log V)\le\int(2nw+F_0).
\end{equation}
Test \(\Delta_k V=n\) with \(\chi(V/i)w/V\). The cutoff derivative has favorable
sign, and the cross term is bounded by \((w\Gamma(\log V)+F_0)/2\). For
fixed \(\ell\) use \(w=\chi(T/(2\ell))^2e^{tW}\), \(t=0,1\). The required \(F_0\)
is bounded by \(C_\ell  e^{tW}(H_0+\Gamma Y)\) on \(T\le4\ell\), integrable by
\eqref{expenergy} and the lower bound for \(W\) there. Since \((1+Z)^2\le
C_\ell (1+e^W)\) on \(T\le2\ell\), multiplying by \(\chi(V/J)\) introduces an
error tending to zero as \(J\to\infty\). Diagonal selection proves \eqref{cut}.

On a small
coordinate ball, \(Z+C|x|^2\) is nonnegative and subharmonic for large
\(C\). Hence \(Z\in W^{1,2}_{\rm loc}\) by \cite[Theorem~3.1]{PVV} with
exponent two. Put \(\Phi(s)=s+\epsilon(s-\log(1+s))\), \(0<\epsilon<1\). Test
with \(\xi^2 v\Phi'(Z)\), admissible by nonnegative smooth approximation in
\(W^{1,2}\), and subtract the equation for \(v\) tested with \(\xi^2 \Phi(Z)\).
Since \(s\Phi'(s)\ge \Phi(s)\ge s\),
\[
 \int \xi^2\left(hZ+\frac{\epsilon v\Gamma(Z)}{(1+Z)^2}\right)
 \le (1+\epsilon)\int \xi^2vF+
 2\int \xi\{\Phi(Z)\Gamma(\xi,v)-v\Phi'(Z)\Gamma(\xi,Z)\}.
\]
Cauchy's inequality absorbs the last derivative of \(Z\). The remaining
error is at most
\(\epsilon\int\Gamma(v)/v+C\epsilon^{-1}\int v(1+Z)^2\Gamma(\xi)\).
Use \eqref{cut} and \eqref{entropy} and let \(\epsilon\downarrow0\). The assertion about
representatives follows by taking local subharmonic representatives after
the same quadratic correction.
\end{proof}

\begin{lemma}\label{removable}
Let \(v\) be locally bounded on a K\"ahler manifold. Suppose that
\(\ddc v\ge-Cg\) locally off an analytic hypersurface, that \(v\)
takes its upper regularized values on the hypersurface, and that
\(\Delta_g v\ge F(x,v)\) holds distributionally off it, with locally
bounded right-hand side. Then this inequality holds on the whole
manifold.
\end{lemma}
\begin{proof}
Locally let \(h=0\) define the hypersurface and choose \(C'\) so
that \(w=v+C'|z|^2\) is plurisubharmonic off it. For \(\epsilon>0\)
extend \(w+\epsilon\log|h|\) by \(-\infty\) on the hypersurface.
The extension is plurisubharmonic by restriction to complex lines
\cite[Section~1]{D}. Letting \(\epsilon\downarrow0\) in
\(L^1_{\rm loc}\) gives \(\ddc w\ge0\) on the whole chart.
Thus \(\Delta_g v\) is a measure with
nonnegative singular part. Since the hypersurface has zero volume,
the asserted inequality follows.
\end{proof}

An increasing convex composition preserves the local lower
bound for the Levi form when its derivative is bounded on the range. This
follows first by the chain rule, then by local plurisubharmonic
regularization.

For the functions \(F\) below, convex in the second variable, it is enough
to check the inequality on smooth upper tests. For each affine supporting
function of the second variable this follows from the equivalence of linear viscosity and distributional
inequalities \cite[Theorems~9.2 and~9.3]{HLlinear}. A smooth zeroth order term of either sign is
allowed locally by dividing by a positive strict supersolution on a small
ball, for example \(1-C|x|^2\) in centered coordinates. Use a countable
family of supports at rational levels and take the supremum of the resulting
bounds on the absolutely continuous density. For the constant lower test
levels in a positive part or in a flat portion of a convex composition the
required inequality follows from the constant function itself.

\subsubsection{A gradient estimate by iteration of Bergman kernels}\label{bergrec}
We prove that for an integer \(b>A+3\) and any real
\(h\in C_c^\infty(U)\),
\begin{equation}\label{gradres}
 f=R_b h\qquad\Longrightarrow\qquad \sup_U\Gamma(f)<\infty .
\end{equation}
In local holomorphic coordinates on \(U\) set
\[
  \begin{gathered}
 \theta=\log\det g+u,\qquad \phi=\log\det k,\\
 \mathcal F(z,x)=(z+\bar z)h(x)+B_1|z|^2,\qquad B_1>4\sup\Gamma(h).
 \end{gathered}
\]
Thus \(\ddc\theta=k,\ \ddc\phi\le Ak\). On a small parameter disk,
\(b\theta-\phi+\mathcal F\) is jointly plurisubharmonic. Indeed, the pure
space part dominates \(2k\) after shrinking the disk on the support of
\(h\), and the mixed term along \(x(z)=x_0+zv\) has modulus at most
\(2\sqrt{\Gamma(h)k[v]}\), where \(k[v]=k(v,\bar v)\).
Also
\[
 P_z=(z+\bar z)f+(B_1/b)|z|^2,\qquad (b-\Delta_k)P_z=\mathcal F ,
\]
and the disk can be chosen so \(|P_z|<1\).

For a local weight \(\Psi\) on \(K_U^{m-1}\), let \(K(\Psi)\) be the supremum of
\(|s_{\rm loc}|^2\) over holomorphic \(m\)-canonical sections with \(\int
|s_{\rm loc}|^2e^{-\Psi}d\lambda\le1\), using coordinate Lebesgue measure.
Here \(s_{\rm loc}\) is the coefficient in the coordinate frame, and
\(|s_{\rm loc}|^2 e^{-\Psi}d\lambda\) is independent of the coordinates. Increasing the weight increases the kernel and a
constant shift multiplies it by the corresponding exponential. For each
integer \(m>b\) set \(y_{m,0}=-2\). Suppress \(m\) in the subscripts and
define the next \(m^2\) iterates by
\begin{equation}\label{kern}
 e^{m(\theta+y_{i+1})}
  =e^{m(\theta-2)}+(\pi/m)^n K\big(m\theta-\phi+(m-b)y_i+\mathcal F\big).
\end{equation}
This is increasing in \(i\). Each \(\theta+y_i\) is jointly plurisubharmonic
by the variation theorem for the twisted Bergman kernel on Stein families
\cite[Theorem~1.6 and the remarks following it]{DWZZ}, since the weight in \eqref{kern}
is \((m-b)(\theta+y_i)+b\theta-\phi+\mathcal F\).
By \eqref{limitaux}, \(V\) is a strictly plurisubharmonic exhaustion,
so \(U\) is Stein \cite[Section~3.1]{Forst}. We apply the variation
theorem to the \(L^2\) kernel with values in \(K_U^{m-1}\). Evaluation
along a holomorphic graph is a holomorphic dual section, and its squared
norm is the kernel in that frame. Taking the logarithm of the sum in
\eqref{kern} preserves plurisubharmonicity even at a zero of the kernel.

\step{Local upper bounds near the divisor.}
On a coordinate unit ball relatively compact in \(X\), \(d_0=1-|x|^2\), we claim
\begin{equation}\label{kernelupper}
        w_i=u+y_i\le J(x)=C-a\log d_0,\qquad ab\ge2n .
\end{equation}
In terms of \(w_i\) the weight is
\((m-1)\log\det g+(m-b)w_i+bu-F_N(u)+\mathcal F\).
The last three terms together have a local upper bound by \eqref{limitaux}
and \(b>A\). Assuming \(w_i\le J\), on a ball of radius \(c d_0/\sqrt m\)
subtract the real part of an affine holomorphic function matching the linear
terms of \((m-1)\log\det g+(m-b)J\). Its quadratic remainder is uniformly
bounded since \(|\nabla^2 J|\le C_a d_0^{-2}\) there. The resulting
holomorphic coefficients are square integrable across the removed analytic
set and extend across it. The submean inequality gives
\[
 (\pi/m)^n e^{-m\log\det g}K\le C_a d_0^{-2n}e^{(m-b)J}.
\]
Choose \(C\) to dominate \(u\) and make \(C_a e^{-bC}\le1/2\). This proves
\eqref{kernelupper} by induction.

\step{Upper test functions for the limit.}
Set \(\widetilde y_m=y_{m,m^2}\) and
\[
 y_\infty(z,x)=\limsup_{m\to\infty,\,(z',x')\to(z,x)}\widetilde y_m(z',x').
\]
The upper regularizations of the tail suprema of \(\theta+\widetilde y_m\) are jointly
plurisubharmonic by \eqref{kernelupper}. They decrease to \(\theta+y_\infty\).
Suppose \(\eta\) touches \(y_\infty(z,\cdot)\) from above at \(x\) with \(y_\infty>-2\).
Then
\begin{equation}\label{up}
        k+\ddc\eta\ge0,\qquad \det(k+\ddc\eta)\ge e^{by_\infty-\mathcal F}\det k .
\end{equation}
The first assertion is the upper test criterion. Make contact strict by
adding a fourth power. Choose a sequence \(z_m\to z,\ x'_m\to x\) realizing
the upper limit, passing to a subsequence of degrees if necessary. Maximize
\(\widetilde y_m(z_m,\cdot)-\eta\) on a small closed ball about \(x\). Strictness gives
interior maximizers \(x_m\to x\) with maximum \(S_m\to0\). The previous
iterate is at most \(\widetilde y_m\) by monotonicity. Hence the kernel weight in the
final step is bounded on this ball by
\[
 m(\theta+\eta)+(m-b)S_m-\phi-b\eta+\mathcal F(z_m,\cdot).
\]
Remove the pluriharmonic Taylor terms of \(\theta+\eta\) at \(x_m\). For any
fixed positive Hermitian matrix \(P>\ddc (\theta+\eta)(x)\), the remaining
increment is bounded above by \(P[\zeta]=P(\zeta,\bar\zeta)\) on a fixed small ball. The
Gaussian mean inequality on this ball for holomorphic coefficients has
denominator
\(\int e^{-mP[\zeta]}d\lambda\sim(\pi/m)^n/\det P\), by scaling. The
oscillation of \(-\phi-b\eta+\mathcal F\) can be made arbitrarily small.
Divide \eqref{kern} by its left side. The first term on the right vanishes exponentially
and the other term is at most
\((1+o(1))\det P\,e^{-bS_m-\phi-b\eta+\mathcal F}\)
up to this arbitrarily small oscillation factor. Let \(P\downarrow
\ddc (\theta+\eta)(x)\). This proves \eqref{up}.

We next prove \(u+y_\infty\le C(1+T)\) with a global constant. On \(B_g(x,2r(x))\)
take \(H=C(1+T(x))\) bounding \(u\) and \(|\mathcal F|\). On \(u+y_\infty>H\),
\eqref{up}, \eqref{MA} and the trace inequality imply
\[
 \Delta_g (u+y_\infty-H)\ge n\exp((u+y_\infty-H)/n)-|R|
\]
in upper tests, since \(F_N(H)=H,\ F_N'\le A<b\). Set \(v=e^{\psi(u+y_\infty-H)}\).
On the increasing part of this composition we can invert it on upper tests.
Convexity gives
\[
 \Delta_g v\ge n v^{1+1/n}-(|R|+ne)v .
\]
Indeed, above level one of the argument of \(\psi\) the slope is one, and
below it the right side is at most \(-|R|v\). The chart bound makes \(v\)
locally bounded across the divisor. Since \(\ddc(u+y_\infty)\ge\Ric(g)\),
the complex Hessian of \(v\) is locally bounded below.
Lemma~\ref{removable} gives the scalar inequality on the whole ball.
After a local quadratic correction, \cite[Theorem~3.1]{PVV} gives
\(v\in W^{1,2}_{\rm loc}\). Apply \eqref{absorb}
to get \(v(x)\le C r(x)^{-2n}\). By \eqref{Tvolume}, this proves
the growth bound.

Taking the \(k\)-trace in \eqref{up} yields \(\Delta_k y_\infty\ge by_\infty-\mathcal F\)
wherever \(y_\infty>-2\). Consequently \(Z=(y_\infty-P_z)_+\) satisfies
Lemma~\ref{growthcompare} with \(F=0\), and \(y_\infty\le P_z\).

\step{The central fiber.}
We verify \(y_\infty(0,\cdot)\ge0\). Fix \(0<\epsilon<1/2\) and set
\(a_i=\min_U(y_i(0,\cdot)+\epsilon V)\). For fixed \(m,i\) the kernel is
continuous in the space variable, by the local submean and Cauchy bounds on
unit sections. All minimizing points lie in one compact set for fixed
\(\epsilon\), since \(y_i\ge-2\) and the upper bound at any fixed point is
uniform. The weight in \eqref{kern} dominates
\[
 (m-b)a_i+(m-1)\theta_\epsilon+\Psi_\epsilon,\qquad
 \theta_\epsilon=\theta-\epsilon V,\quad
 \Psi_\epsilon=u-F_N(u)+(b-1)\epsilon V\ge0 .
\]
Here \(\ddc \theta_\epsilon=(1-\epsilon)k\). On compact sets the kernel for the last two
terms satisfies uniformly
\begin{equation}\label{lowerkernel}
 (\pi/m)^n K((m-1)\theta_\epsilon+\Psi_\epsilon)
 \ge (1-o(1)) e^{(m-1)\theta_\epsilon+\Psi_\epsilon}\det \ddc \theta_\epsilon .
\end{equation}
To prove \eqref{lowerkernel}, use the local frame in the construction
of \eqref{jets}, now for \(\theta_\epsilon\). Multiply the constant section with
coefficient one in this frame by a cutoff. Its squared norm is
\((1+o(1))(\pi/m)^n e^{-\Psi_\epsilon(x)}/\det \ddc \theta_\epsilon(x)\)
by rescaling the Taylor expansion, uniformly by compactness. Correct its
\(\bar\partial\) with the unperturbed weight \((m-1)\theta_\epsilon\) and the cutoff
logarithmic pole at the center. The solution has zero value and
exponentially small norm, also with \(\Psi_\epsilon\) added since \(\Psi_\epsilon\ge0\). The
complete background for this top-form estimate can be \(g+\ddc (V^2)\), complete
because \(V\) is proper and its differential bounded in that metric.
Restoring the frame proves the bound.

Since \(\det \ddc \theta_\epsilon=(1-\epsilon)^n e^\phi\), for every \(L_0\) with
\(e^{bL_0}<(1-\epsilon)^n\) and all sufficiently large \(m\),
\(ma_{i+1}\ge(m-b)a_i+bL_0\).
Iterating this inequality and using \(a_0\ge-2\) gives
\[
 \widetilde y_m(0,x)+\epsilon V(x)\ge L_0-(2+|L_0|)(1-b/m)^{m^2}
                      \ge L_0-(2+|L_0|)e^{-bm}.
\]
Let \(m\to\infty\) and then let \(\epsilon\downarrow0\) with
\(L_0\uparrow0\). Together with \(y_\infty\le P_z\) and \(P_z|_{z=0}=0\), this
gives equality on the central fiber. Hence \(\theta+P_z\) touches
\(\theta+y_\infty\) from above at \(z=0\). Along every line \(x(z)=x+zv\),
plurisubharmonicity gives
\[
                k[v]+2\Re\partial f(v)+B_1/b\ge0 .
\]
Minimizing over \(v\) proves \(\Gamma(f)\le B_1/b\) and hence \eqref{gradres}.

\subsubsection{The metric completion}
Let \(d_k\) be the distance induced by \(k\) on \(U\). We extend
\(\mu=k^n\) by zero to the metric completion of \((U,d_k)\).
The set \(U\) is connected since any path with endpoints in \(U\)
can be perturbed to avoid the complex hypersurface \(\{\Xi=0\}\).
Fix \(b>A+3\) as in \eqref{gradres} and a nonzero
\(h\in C_c^\infty(U)\), \(h\ge0\). The strong maximum
principle gives \(v=R_b h>0\). Outside \(\supp h\) put
\(t=\log(v+\epsilon),\ w=\Gamma(t),\ p=bv/(v+\epsilon)\). The Bochner formula and \eqref{auxric} give
\[
      \Delta_k w+2\Gamma(t,w)\ge(p-w)^2/n-Aw+2b\epsilon w/(v+\epsilon).
\]
Here \(\Delta_k t=p-w\). For \(w>C\) the right side is at least \(w\), with \(C\)
also chosen above \(\sup_{\supp h}\Gamma(v)/v^2\). Thus
\((v+\epsilon)\psi(w-C)\) has Laplacian at least itself. It is bounded for
fixed \(\epsilon\) by \eqref{gradres} and so vanishes by
\eqref{bounded}. Letting \(\epsilon\downarrow0\) gives \(v(y)\ge
v(x)e^{-C'd_k(x,y)}\). Since \(v\) is integrable by \eqref{mass}, every ball has finite
volume and all Gaussian distance weights are integrable.

We verify the Bakry--\'Emery curvature-dimension condition on the completion. First
\eqref{hardy} applied to \(w=f^2\) shows that \(\chi(V/i)f\to f\) in
\(W^{1,2}\) for every smooth finite-energy \(L^2\) function. By local
smoothing and a partition of unity this gives \(W^{1,2}=W^{1,2}_0\). The
Cheeger energy of the completion agrees with half the ordinary real gradient
energy. Indeed, restrictions of Lipschitz functions have ordinary gradient
bounded by the local slope, giving one inequality by relaxation. Conversely
compactly supported smooth functions extend by zero and have the same local
slope almost everywhere, which gives the reverse inequality by density.
Localization identifies the gradient densities. A function with weak real
gradient bounded by one has a 1-Lipschitz representative on \(U\) by the
local Sobolev property in smooth charts and integration along curves, hence
on the completion.

For \(f=R_bh\), \(h\in C_c^\infty(U)\), \(Z=\Gamma(f)\) is bounded and
integrable. The Bochner formula and \eqref{auxric} give
\[
 \Delta_k Z\ge P=(\Delta_k f)^2/n+2\Gamma(\Delta_k f,f)-AZ .
\]
The right side is bounded and belongs to \(L^1\cap L^2\) by \(\Delta_k f=bf-h\). For
\(\lambda\ge1\) put \(Z_\lambda=R_\lambda(\lambda Z-P)\). Equation \eqref{bounded}
gives \(Z_\lambda\ge Z\) and \(\Delta_k Z_\lambda=\lambda(Z_\lambda-Z)+P\ge P\).
Since \(Z_\lambda\to Z\) in \(L^2\), testing with any bounded
nonnegative \(\phi_0\) in the domain of \(\Delta_k\) with bounded
Laplacian gives
\(\int Z\Delta_k\phi_0\ge\int\phi_0P\).
For general \(f\) in the generator domain with \(\Delta_k f\in W^{1,2}\),
approximate \((b-\Delta_k)f\) in the \(W^{1,2}\) norm by compactly supported smooth \(h\).
The spectral theorem gives convergence of both \(f\) and \(\Delta_k f\) in the form
norm, so every pairing passes to the limit. In particular \(\Gamma(f)\),
\((\Delta_k f)^2\) and \(\Gamma(\Delta_k f,f)\) converge in \(L^1\) along the approximation.
Since the real Laplacian of \(k\) is \(2\Delta_k\) and
\(|\nabla f|_{k_{\mathbb R}}^2=2\Gamma(f)\), multiplication by four
gives the real Bochner inequality \(\mathrm{BE}(-A,2n)\).

The completion is a complete separable length space, and the measure
has full support. Gaussian integrability, the quadratic Cheeger energy
and the Sobolev-to-Lipschitz property verify the hypotheses of
\cite[Assumption~4.2, Proposition~4.9 and Theorem~4.19]{EKS}.
Hence the completion satisfies the reduced Riemannian
curvature-dimension condition \(\mathrm{RCD}^*(-A,d)\).
Let \(B_k(x,\ell)\) denote a ball in the completion,
\(m_k(x)=\mu(B_k(x,1))\), and \(p_t(x,y)\) the heat kernel of
\(\Delta_k\) with respect to \(\mu\). Uniformly in \(N\),
\begin{equation}\label{RCD}
 \begin{aligned}
 \mu(B_k(x,\ell))&\le C e^{C\ell},&
 m_k(y)&\ge c e^{-Cd_k(x,y)}m_k(x),\\
 p_1(x,y)&\le C m_k(x)^{-1}e^{-c d_k(x,y)^2}. &&
 \end{aligned}
\end{equation}
The volume inequalities follow from relative volume comparison at a smooth
point and inclusion \(B_k(x,1)\subset B_k(y,1+d_k(x,y))\). The infinitesimal
density of \(k^n\) at any smooth point is the same dimensional constant. The
heat kernel for \(\Delta_k\) at time one is the real heat kernel at time \(1/2\),
so the last estimate follows from \cite[Theorem~1.2]{JLZ}. We also use the consequence of
distance Laplacian comparison \cite[Corollary~5.15]{GigliD} that if \(s=d_k(x,\cdot)<2\) and
\((4-s^2)^2 e^u\) has a local maximum at a smooth point, then
\begin{equation}\label{distmax}
              (4-s^2)^2 \Delta_k u\le C .
\end{equation}
Indeed, \(\Delta_k (s^2/2)\le C\) distributionally there and \(\Gamma(s^2/2)=s^2/2\)
almost everywhere. Apply the chain rule to \(-2\log(4-s^2)\) and use the
lower contact inequality for the resulting continuous supersolution
\cite[Theorems~9.2 and~9.3]{HLlinear}.

\subsection{Local regularity and agreement of the limits}\label{limit}
Use subscripts \(N\) for the solutions on a fixed \(U\), their measures
\(\mu_N\), distances \(d_N\), and unit volumes \(m_N\). We suppress the
subscript in calculations for one solution.

\subsubsection{Two integral estimates for pluricanonical sections}
Let \(\sigma\) be a holomorphic section of \(K_X^j\) such that
\(q=|\sigma|_g^{2/j}\) and \(q^\lambda\) are integrable on \(X\),
where \(0<\lambda\le1\). Set \(H=e^Wq^\lambda\) and \(Z=\log H\)
where \(H>0\). By \eqref{MA} and \eqref{slopes},
\begin{equation}\label{sectionid}
 \ddc Z=-(1-\lambda)\Ric(g)-k,\qquad H\,d\mu\le q^\lambda dV .
\end{equation}
We claim
\begin{align}
 H(y)&\le \frac{C}{m_k(y)}\int_U e^{-cd_k(y,z)^2}H(z)\,d\mu(z),\label{mean}\\
 (1-\lambda)^n\int_U H\big(-\Ric(g)\big)^n&\le\int_X q^\lambda\,dV.\label{mixedvolume}
\end{align}
The constant in \eqref{mean} depends only on dimension and \(A\). In
particular, \eqref{mean} bounds \(H(y)\) once we have a positive
lower bound on \(m_k(y)\). We use \eqref{mixedvolume} to obtain such
a lower bound on a coordinate neighborhood.

For \(t>0\), \(P=\psi(Z-\log t)\) extends by zero near each zero of \(q\).
It satisfies \(\Delta_k P\ge-n\), \(P^2+P\le C H/t\), and \(P\le C_t(1+T+W_+)\) by
\eqref{submean} and \eqref{growth}. Apply Lemma~\ref{growthcompare} with
\(F=bP+n\) and use self-adjointness and \eqref{mass}. Thus \(P\le
bR_bP+n/b\). The positive map \(bR_b\) preserves constants by the same
identity, so iteration at \(b=l\) gives \(P\le(lR_l)^lP+n\). Spectral
convergence in \(L^2\) and the continuous heat kernel representative give
\(P\le e^{\Delta_k} P+n\) everywhere. At \(t=H(y)e^{-n-2}\), \(P(y)\ge n+1\). Hence
\((e^{\Delta_k} P)(y)\ge1\), and \(P\le H/t\) implies \(H(y)\le e^{n+2}(e^{\Delta_k} H)(y)\).
Apply \eqref{RCD}.

For \eqref{mixedvolume} we use
\[
 A_1=k+\ddc P
 =(1-\psi')k-\psi'(1-\lambda)\Ric(g)+\psi''\,dZ\wedge d^cZ\ge0.
\]
For an integer \(0\le a<n\) put
\[
 \mathcal P=A_1^a k^{n-a-1},\quad D_a=k\wedge\mathcal P,\quad
 D_{a+1}=A_1\wedge\mathcal P,\quad E(f)=df\wedge d^cf\wedge\mathcal P .
\]
For a compactly supported function \(\eta\), Stokes' theorem and
completion of the square give
\[
 \int\eta^2e^P D_{a+1}\le\int e^P(\eta^2D_a+E(\eta)).
\]
For a Lipschitz distance cutoff \(\chi\) equal to one on a ball of radius
\(\ell\), zero beyond \(2\ell\), \(d\chi\wedge d^c \chi\le C \ell^{-2}k\), put
\(f=\chi^{a+1},\ \zeta=\chi^{a+2}\). Such cutoffs need not have compact support
in \(U\). Use \(\eta=\zeta F_J/J,\ F_J=\psi(J-\log V)\). Since \(\ddc V=k\), the
identity \(\ddc (-\log V)=d\log V\wedge d^c \log V-k/V\), convexity and \(0\le\psi'\le1\)
imply \(\ddc F_J\ge dF_J\wedge d^c F_J-k\), so a second integration by parts gives
\[
 \int \zeta^2 E(F_J)\le 2\int \zeta^2D_a+4\int E(\zeta).
\]
The integration involves only compactly supported derivatives of \(F_J\),
and Lipschitz tests follow by local approximation. On the fixed ball \(e^P\)
is bounded by \eqref{mean} and \eqref{RCD}. Since \(E(\zeta)\le C \ell^{-2}
f^2D_a\), the term containing \(J^{-2}E(F_J)\) tends to zero provided \(\int
e^P f^2D_a<\infty\). This holds at \(a=0\) by \(te^P\le t+H\). Induction on \(a\) and
Fatou's lemma yield
\[
 \int\chi^{2n+2}te^P A_1^n\le (1+C/\ell^2)^n\int\chi^2 te^P\,d\mu .
\]
Take \(t=(\ell (1+\int\chi^2d\mu))^{-1}\). On \(H>et\), \(te^P=c_\psi
H,\ A_1=-(1-\lambda)\Ric(g)\), \(c_\psi=e^{\psi(1)-1}\). Everywhere \(te^P\le
c_\psi H+(1+e)t\). Let \(\ell\to\infty\) and use Fatou's lemma and \eqref{sectionid},
proving \eqref{mixedvolume}.

\subsubsection{An integral bound for distances}\label{distances}
Fix \(x_0\in U\) and take \(q=q_{x_0}\) in \eqref{peaks}
with \(\lambda=1-\delta\).
Let \(\mathbb B_t\) denote the polydisc of polyradius \((t,\ldots,t)\)
in coordinates centered at \(x_0\). After rescaling the
coordinates, \(q\ge1/2\) on the closed polydisc of radius
\(4e^{1/2}+4\) contained in \(U\). Since \(-\Ric(g)>0\), it follows
from \eqref{mixedvolume} and \eqref{limitaux} that, for Lebesgue measure \(dx\),
\begin{equation}\label{intpot}
 \int_{\mathbb B_{4e^{1/2}+4}} (e^{W_N}+|W_N|+|Q_N|)\,dx\le C,
                  \qquad Q_N=\log\det g-W_N,\quad \ddc Q_N=k_N .
\end{equation}
Let \(\xi\) be uniformly distributed on the unit polydisc. For \(b>0\), put
\(y_\xi(s)=x+be^{-s}\xi,\ p_\xi=|\dot y_\xi|_{k_N}\). As long as the polydisc at
\(s=-1/2\) is in the chart, the mean \(M(s)=\mathbb E Q_N(y_\xi(s))\)
satisfies
\[
 M''(s)=2\mathbb E p_\xi(s)^2,\qquad M'(\infty)=0 .
\]
To compute \(M''\), add the second derivative in the angular
variable of \(e^{it}\xi\), whose average is zero. The first derivatives
cancel, and the sum of the two real Hessian terms is four times the
Levi form. Convexity and \eqref{intpot} give
\begin{equation}\label{radial}
 \mathbb E\int_0^\infty p_\xi(s)^2ds\le M(-1/2)-M(0)\le C_b .
\end{equation}
Take \(K=\mathbb B_2\), \(x\in K\) and \(b=4\). Integrating up to
\(\log 2\) and changing variables, we obtain a uniform bound for
\(\int_K d_N(y,(x+y)/2)^2\,dy\). Apply the triangle inequality
through the midpoint \((x+y)/2\), square and integrate over
\(K\times K\). The two integrals on the right agree by symmetry.
Fubini's theorem gives \(o_N\in K\) with
\begin{equation}\label{Dint}
       D_N(y)=d_N(o_N,y),\qquad \int_K(D_N^2+|W_N|)\,dy\le C .
\end{equation}
Thus a subset of at least half the coordinate volume has \(D_N^2+|W_N|\le
C'\), and there \(d\mu_N/dV\ge e^{-AC'}\). Relative volume comparison gives
\(m_N(o_N)\ge c>0\). By \eqref{mean} and \eqref{RCD},
\begin{equation}\label{based}
     m_N(y)\ge c e^{-CD_N(y)},\qquad H(y)\le C e^{CD_N(y)} .
\end{equation}

\subsubsection{Local ellipticity and lengths of radial curves}
On \(U\) the map \([s_0:\cdots:s_n]\) has full rank
by \eqref{jacobian}. The pullback of the Fubini--Study form is
\(\omega_{\rm FS}=\ddc(\log F+m\rho)>0\), with \(F=\sum_i|s_i|_g^2\)
and \(\rho\) as in \eqref{exhP}. Put
\[
 \sigma=(1-\lambda)/2,\quad \eta=\sigma/m,\quad
 Z_*=Z+\eta\log F-\sigma\rho,\qquad J=\tr_{k_N}\omega_{\rm FS}.
\]
Then \(\ddc Z_*=\eta \omega_{\rm FS}-k_N\) where \(q>0\). The Chern--Lu inequality \cite[Proposition~7.2]{Rubinstein}
and \eqref{auxric} give
\(\Delta_{k_N} \log J\ge-A-C_nJ\). Choose a fixed \(b\) with \(b\eta\ge C_n+1\).
Thus \(\Delta_{k_N} (\log J+bZ_*)\ge J-A-bn\).

For \(x\in K\), \(s=d_N(x,\cdot)<2\), \eqref{based} implies \(e^{bZ_*}\le C
e^{C D_N(x)-b\sigma\rho}\). By \eqref{limitaux}, \(V_N\le C\rho+C_N\) since
\(T\le j\rho\). Enlarge \(b\), independently of \(N\), so
\(e^{bZ_*}\Gamma_{k_N}V_N\) is bounded on this ball for each fixed \(N\).
Maximize
\[
 (4-s^2)_+^2(1-V_N/L)_+^2 J e^{bZ_*}.
\]
The product extends by zero at zeros of \(q\), and properness puts a
positive maximum in the smooth open set for \(L>V_N(x)\). Apply
\eqref{distmax} there. With \(v_L=1-V_N/L\) the two cutoff errors from
\(2\log v_L\) are \(2n/(Lv_L)\) and \(2\Gamma_{k_N}V_N/(L^2v_L^2)\).
Multiplication by the cutoff factors and comparison with the value at \(x\)
give
\[
 v_L(x)^2J(x)e^{bZ_*(x)}\le C\sup_{s<2}e^{bZ_*}
           +CL^{-2}\sup_{s<2} e^{bZ_*}\Gamma_{k_N}V_N .
\]
First let \(L\to\infty\) for fixed \(N\). On \(K\), \(Z_*\) is bounded below
uniformly by \eqref{limitaux} and \(q,F>0\). Thus \(J(x)\le C e^{CD_N(x)}\).
Since \(\omega_{\rm FS}\ge cg\) on \(K\) and \(\det_g k_N=e^{-G_N(W_N)}\le C\), we
obtain
\begin{equation}\label{ell}
             e^{-C(1+D_N)}g\le k_N\le e^{C(1+D_N)}g\quad\text{on }K .
\end{equation}

Now take \(x\in\mathbb B_1,\ b=1\) in \eqref{radial}. By \eqref{Dint}, which bounds
\(\int_K D_N^2\), a direction \(\xi\) exists with
\(D_N(y_\xi(0))^2+\int_0^\infty p_\xi^2\le C\).
Cauchy--Schwarz gives \(D_N(y_\xi(s))\le C(1+\sqrt s)\). Substituting directly into
\eqref{ell} gives
\begin{equation}\label{radiallength}
 p_\xi(s)\le C\exp(C\sqrt s-s),\qquad
 D_N(x)\le C+C\int_0^\infty\exp(C\sqrt s-s)\,ds\le C' .
\end{equation}
This is uniform in \(x,N\). On the inner polydisc \(q\ge1/2\), so
\eqref{based} bounds \(W_N\) from above and \eqref{limitaux} bounds it from
below. Equation \eqref{ell} now gives uniform ellipticity there. For large
\(N\), \(F_N(u_N)=u_N\) there. The bounded Euclidean Laplacian of \(Q_N\)
gives uniform interior \(C^{1,\beta}\) estimates, and \(\det \ddc Q_N=e^{Q_N}\)
gives interior smooth compactness by \cite[Theorem~1.2]{LLZ} and the interior Schauder estimates
\cite[Theorem~6.2]{GT}.

\subsubsection{Agreement on overlaps}
Write \(u_N,u'_M\) for solutions on \(U,U'\) with possibly different slopes
\(A,A'\). On the intersection use \(\log\det(I+H)\le\tr H\) with background
\(k_N\). For \(Z=(u'_M-u_N)_+\) we get
\begin{equation}\label{overlap}
              \Delta_{k_N}  Z\ge Z-(A'-1)(W_N-M)_+ .
\end{equation}
Indeed, on \(Z>0\) the difference between \(u'_M\) and the
exponent in its equation is at most
\((A'-1)(-u'_M-M)_+\). On compact subsets of \(U\) the function \(Z\) is
bounded even near the other divisor by \eqref{limitaux}. Moreover
\(\ddc (u'_M-u_N)\ge-k_N\) there off that divisor. The positive part preserves
this lower bound, and \eqref{overlap} holds distributionally off the divisor
by convex approximation. Lemma~\ref{removable} extends
\eqref{overlap} to all of \(U\).

By Lemma~\ref{growthcompare}, for \(0\le h\in C_c^\infty(U)\),
\begin{equation}\label{overlapint}
 \int hZ\,d\mu_N\le(A'-1)\int (R_1 h)(W_N-M)_+\,d\mu_N\longrightarrow0,
\end{equation}
as \(M\to\infty\) for fixed \(N\). Indeed, \(W_{N,+}\le C_N V_N\), whose
integral against \((R_1h)\,d\mu_N\) is finite by \eqref{mass}. Thus dominated convergence
applies.

First take \(U'=U\). Every local subsequential limit is at most \(u_N\) for
each fixed \(N\) by testing \eqref{overlapint} on compact subsets. It is
also bounded below by \(\inf_N u_N\) by definition. All subsequences
therefore have the same limit and local smooth compactness gives convergence
of the full sequence. For \(U\ne U'\), fix \(N\), take the primed limit,
then let \(N\to\infty\). Interchanging the two open sets proves equality on
the overlap. The potentials consequently define a smooth global \(u\), and
\(k=-\Ric(g)+\ddc u>0\) satisfies \(k^n=e^u g^n\).
By \eqref{Einstein}, \(\Ric(k)=-k\).

\subsection{Completeness}\label{complete}
To complete the proof of Theorem~\ref{main}, fix an open set \(U\) from \eqref{jacobian}, a point \(o\in U\),
and the corresponding sequence \(k_N\).
Let \(d_k\) be the distance on \(X\) induced by the limiting metric,
and let \(\widehat d\) be the distance of \(r_g^{-2}g\) as in
Section~\ref{sections}.
We shall prove
\begin{equation}\label{proper}
                 \widehat d(o,x)\le C_o\exp(C_o d_k(o,x))\qquad(x\in X).
\end{equation}
Use the coordinates of Section~\ref{distances} centered at \(o\).
By \eqref{based} and \eqref{radiallength}, \(m_N(o)\ge c_o>0\).
Thus \eqref{RCD} gives \(m_N(y)\ge c e^{-Cd_N(o,y)}\) uniformly in \(N\).

\step{A lower bound for the volume ratio.}
For the limiting metric put \(h=k^n/g^n=e^u\). The trace inequality gives
\[
 \Delta_g h=h(\tr_g k-|R|+\Gamma_g u)\ge n h^{1+1/n}-|R|h .
\]
Equation \eqref{absorb} at a fixed fraction of \(br_g(x)\) gives \(h(x)\le C
r_g(x)^{-d}\). Volume comparison \eqref{volcmp} with the infinitesimal Euclidean
density gives \(V_x\le C r_g(x)^d\). Thus
\begin{equation}\label{lower}
                       e^{-u(x)}/V_x\ge c>0 .
\end{equation}

\step{A common measure for all centers.}
For each \(x\in U\) let
\[
 H_{N,x}(y)=e^{-u_N(y)}q_x(y)/V_x.
\]
Equations \eqref{peaks}, \eqref{sectionid} and \eqref{mean}, used with
\(\lambda=1\), give
\[
 \int e^{\epsilon_0\widehat d(x,y)}H_{N,x}(y)\,d\mu_N(y)\le C,\qquad
 H_{N,x}(y)\le C/m_N(y)\le C e^{C d_N(o,y)}.
\]
For a fixed large \(\Lambda\) put \(d\nu_N=e^{-\Lambda
d_N(o,\cdot)}d\mu_N\). Summing the upper volume bound in \eqref{RCD} on unit
annuli gives \(\nu_N(U)\le C\), uniformly in \(N\).

Suppose \(d_N(o,x)\le \ell\) and \(H_{N,x}(x)\ge c/2\) with \(c\) from
\eqref{lower}. By \eqref{mean} we have
\[
 c_1e^{-C_1\ell}\le\int e^{-c'd_N(x,y)^2}H_{N,x}(y)\,d\mu_N(y).
\]
The integral over \(\widehat d(x,y)\ge L\) is at most \(Ce^{-\epsilon_0L}\). Choose
\(L=C_2(1+\ell)\) so this is less than half the left side. On the remaining set
write \(s=d_N(x,y)\). The integrand relative to \(\nu_N\) is bounded by
\(C\exp((C+\Lambda)(\ell+s)-c's^2)\le C_3 e^{C_3\ell}\).
It follows that
\begin{equation}\label{pack}
                \nu_N\big(U\cap B_{\widehat d}(x,L)\big)\ge c_4 e^{-C_4 \ell}.
\end{equation}
The constants here are independent of both \(N\) and the center \(x\).

\step{The length of a curve.}
Take \(x\in U\) and \(\ell=d_k(o,x)+1\). There is a piecewise smooth path in
\(U\) joining \(o\) to \(x\) of \(k\)-length strictly less than \(\ell\).
Indeed, approximate a shorter path in \(X\) by coordinate polygons with
vertices in \(U\). On each complex line containing an edge the local
defining function of the divisor is nonzero at the endpoints. Its zeros on
the segment are finite, and small semicircles around them add arbitrarily
little length.

This fixed path has compact image in \(U\). Smooth convergence gives a
single \(N\) for which its \(k_N\)-length is less than \(\ell\) and
\(e^{u-u_N}\ge1/2\) throughout the path. Since \(q_y(y)=1\), \eqref{lower}
gives \(H_{N,y}(y)\ge c/2\) at every point of the path. Take one point at
each attained level \(2jL\) of the continuous function \(\widehat d(o,\cdot)\), for
integers \(0\le j\le \widehat d(o,x)/(2L)\). The open \(\widehat d\)-balls of radius \(L\)
about these points are disjoint. By \eqref{pack},
\[
 \left(1+\left\lfloor\frac{\widehat d(o,x)}{2L}\right\rfloor\right)c_4 e^{-C_4\ell}
                    \le\nu_N(U)\le C .
\]
Since \(L=C_2(1+\ell)\), this proves \eqref{proper} on \(U\). Both distances
induce the manifold topology, so density gives the same bound on \(X\).
By \eqref{properbackground} with \(M=1\), closed \(\widehat d\)-balls
are compact. Each closed \(k\)-ball about \(o\) is a closed subset
of such a ball by \eqref{proper}. The Hopf--Rinow theorem now proves
that \(k\) is complete. \hfill\qedsymbol

\end{document}